\pdfoutput=1
\documentclass[11pt,letterpaper]{amsart}
\usepackage{pinlabel}
\usepackage{amsmath} 
\usepackage{cjhebrew}
\usepackage{graphicx} 
\usepackage{subcaption}
\usepackage{tikz-cd}
\setkeys{Gin}{keepaspectratio}
\usepackage{hyperref}
\usepackage{url}
\usepackage{bm}
\usepackage{mathabx}
\usepackage[left=1.25in,top=1in,right=1.25in,bottom=1in,head=.1in]{geometry}
\usepackage{xcolor}
\usepackage{tikz}
\usepackage{adjustbox}
\usepackage[normalem]{ulem} %
\usepackage{enumerate}
\usepackage{hyperref}
\usepackage{comment}

\usepackage{verbatim}
\newcommand{\items}{\begin{itemize}[leftmargin=25pt,rightmargin=15pt]
  \setlength\itemsep{2pt}}


\usepackage[style=alphabetic, maxalphanames=99, backend=biber,maxcitenames=99,maxbibnames=99]{biblatex}
\newcommand{\stopitems}{\end{itemize}}

\usepackage[textsize=scriptsize]{todonotes}

\usepackage{amsmath,amssymb,booktabs,longtable}

\usepackage{fancyhdr}
\newtheorem{theorem}{Theorem}[section] 
\newtheorem*{theorem*}{Theorem}
\newtheorem{lemma}[theorem]{Lemma}
\newtheorem{conjecture}[theorem]{Conjecture}

\newtheorem*{conjecture*}{Conjecture}
\newtheorem*{question*}{Question}
\newtheorem*{lemma*}{Lemma}
\newtheorem{proposition}[theorem]{Proposition}
\newtheorem{corollary}[theorem]{Corollary}
\newtheorem*{corollary*}{Corollary}
\theoremstyle{definition}
\newtheorem{definition}[theorem]{Definition}

\newtheorem{remark}[theorem]{Remark}

\newtheorem*{example*}{Example}
\newtheorem*{remark*}{Remark}
\newtheorem*{remarks*}{Remarks}
\newtheorem*{addenda*}{Addenda}
\newtheorem*{construction*}{Construction}

\renewcommand{\phi}{\varphi}

\newcommand{\unred}[1]{ \ignorespaces}  

\title{On the spin number of configurations of vanishing cycles}

\author{Juan Muñoz-Echániz}
\address{Department of Mathematics, State University of New York, Stony Brook, 11794, USA}
\email{juan.munoz-echaniz@stonybrook.edu}

\begin{document}
\setlength{\headheight}{12.0pt}

\begin{abstract}
We study a lattice-theoretic invariant of configurations of $(-2)$--spheres in smooth $4$-manifolds called the \textit{spin number} in our previous work \cite{KLMME3}, where it was related to Seiberg--Witten theory. We prove a formula for the spin number of configurations of vanishing cycles of weighted-homogeneous isolated hypersurface singularities of complex surfaces, which describes the spin number in terms of the spectrum of the singularity. As topological applications, we construct new exotic diffeomorphisms of complex surfaces and symplectic $4$-manifolds; in particular, we obtain the first examples of exotic diffeomorphisms of $4$-manifolds given by Seifert-fibered Dehn twists along $3$-manifolds with $b_1 >0$.


\end{abstract}
\maketitle

\section{Introduction}

A recent development in the study of smooth mapping class groups of $4$-manifolds is the discovery of the following phenomenon, using Seiberg--Witten theory (\cite{KLMME1,baraglia-konno-irreducible,KLMME3}): for a smooth $4$-manifold $X^4$ with a configuration of smoothly embedded spheres $S_1 ,\ldots , S_n \subset X$ with self-intersection $-2$, the composition of Dehn twists $\tau_{S_1} \cdots \tau_{S_n}$ can be an \textit{exotic} diffeomorphism of $X$ (i.e. one which is topologically, but \textit{not} smoothly, isotopic to the identity map on $X$). 

In recent work of the author and collaborators \cite{KLMME3}, we deduced such a phenomenon from the non-vanishing of certain lattice-theoretic invariant $\Delta_X (S_1 , \ldots , S_n )$ of a configuration of $(-2)$--spheres in a smooth $4$-manifold that we called the \textit{spin number}. In this article, we establish a general formula for the spin number of configurations of $(-2)$--spheres arising as vanishing cycles of \textit{weighted-homogeneous} isolated hypersurface singularities (Theorem \ref{theorem:spin_weights} and Corollary \ref{corollary:spectrum}). This formula describes the spin number in terms of the \textit{spectrum} of the hypersurface singularity \cite{steenbrink-mixed,steenbrink-spectrum} (a Hodge-theoretic invariant), and suggests a conjectural formula in the general case (Conjecture \ref{conjecture:spectrum}). We also provide some topological applications resulting from this formula and our previous work \cite{KLMME3} to construct new exotic diffeomorphisms of $4$-manifolds (Corollaries \ref{corollary:embedding1} and \ref{corollary:embedding2}).

\subsection{The spin number}

We begin with an algebraic-topological definition of the spin number introduced in \cite[Definition 2.3]{KLMME3}, whose equivalence to the original definition follows essentially from \cite[Corollary 2.14]{KLMME3}. We recall its lattice-theoretic formulation in Definition \ref{definition:spinnumber}.

Let $V$ be a vector space over $\mathbb{R}$ endowed with a non-degenerate quadratic form, with maximal positive-definite subspace, resp. negative-definite subspace, of dimension denoted $b^{+}(V)$, resp. $b^{-}(V)$. Let $O^+ (V) \cong O^+ (b^+(V), b^-(V))$ denote the Lie group of linear isometries of $V$ which preserve the orientation of the maximal positive-definite subspace. For an element $s \in V/\pm$ (defined up to sign) with square $s\cdot s= -2$, let $R_{s} \in O^+ (V)$ denote the isometric involution of $V$ given by a reflection across $s_i$ (that is, $R_{s} (v) = v + (v\cdot s)s$ for $v \in V$).

Let $s_1 , \ldots , s_n \in V/\pm$ be an ordered collection of elements with square $-2$ such that the composition $R_{s_1} \circ \cdots \circ R_{s_n} = \mathrm{Id}_V $. We define its spin number $\Delta_{V}(s_1 , \ldots , s_n )$, as follows. 
Let $\Sigma_n$ denote a $2$-dimensional sphere with $n$ ordered marked points, which we regard as an orbifold surface with an orbifold point of isotropy order $2$ at each marked point. The relations $R_{s_i}^2 =1$ and $R_{s_1} \circ \cdots \circ R_{s_n}=\mathrm{Id}_V$ endow $\Sigma_n$ with a representation of the orbifold fundamental group (since $\pi_1^{orb}(\Sigma_n)= \langle \gamma_1 , \ldots , \gamma_n \, | \, \gamma_i^2 =1 \, , \, \gamma_1 \cdots \gamma_n =1\rangle$)
\[
\rho : \pi_1^{orb}(\Sigma_n)  \to O^+ (V)
\]
which we regard as a flat orbifold vector bundle $V_\rho \to \Sigma_n$. Since $O^+(V)$ has maximal compact subgroup $SO(b^+(V)) \times O(b^- (V))$, we may choose an orientable subbundle $K \subset V_\rho$ of maximal positive-definite subspaces in a unique way up to contractible choices (hence $\mathrm{rank}K = b^+ (V)$). Furthermore, from $s_i\cdot s_i < 0$ one can show that $K$ is the pullback of an honest vector bundle $|K| \to |\Sigma_n|$ over the underlying coarse space $|\Sigma_n|=S^2$.

\begin{definition}\label{definition:spinnumber_AT}
Let $s_1 , \ldots , s_n \in V/\pm$ be as above. If $b^+(V) =2$, we make a further choice of orientation of a maximal positive-definite subspace of $V$ (which then induces an orientation of the vector bundle $|K|$). The \textit{spin number} of $s_1 , \ldots , s_n$ is defined in terms of the Euler class or second Stiefel--Whitney class of the rank-$b^+(V)$ vector bundle $|K|$ as:
\[
\Delta_{V}(s_1 , \ldots , s_n ) = \begin{cases}
0 &  \text{if} \quad b^+ (V) < 2\\
\langle e(|K|) , [|\Sigma_n|] \rangle \in \mathbb{Z} & \text{if} \quad b^+ (V) =2\\
\langle w_2 (|K|) , [|\Sigma_n|] \rangle \in \mathbb{Z}/2 & \text{if} \quad b^+ (V) >2 
\end{cases}.
\]
\end{definition}
\begin{remark}\label{toledo}
When $b^+(V) =2$ the spin number $\Delta_{V}(s_1 , \ldots , s_n )$ is a well-known invariant: by definition, it coincides with the \textit{Toledo invariant} $\tau_\rho \in \mathbb{Z}$ of the orbifold surface representation $\rho$ in the Lie group $O^+ (V)\cong O^+ (2, b^- (V) )$ of Hermitian type (\cite{wienhard}).
\end{remark}

We will only consider the spin number in the following topological context. Let $M^4$ be a compact oriented smooth $4$-manifold with boundary (possibly $\partial M = \emptyset$) equipped with smoothly embedded $(-2)$--spheres $S_1 , \ldots , S_n$ disjoint from $\partial M$, such that the map on $H_2 (M,\mathbb{R})$ induced by the composition of Dehn twists $\tau_{S_1}  \cdots \tau_{S_n}$ is trivial. Then define $V$ as the quotient vector space of $H_2 (M,\mathbb{R})$ by the kernel of the intersection pairing (thus $V$ carries a non-degenerate quadratic from), and define $s_1 , \ldots , s_n \in V/\pm$ as the images of the fundamental class $[S_1 ] , \ldots , [S_n] \in H_2 (M , \mathbb{R})/\pm$. We define the \textit{spin number of the configuration of spheres} $S_1 ,\ldots , S_n \subset M^4$ as 
\[
\Delta_M (S_1 ,\ldots , S_n ) := \Delta_V (s_1 , \ldots , s_n ).
\]


\subsection{The spin number of an isolated hypersurface singularity and the spectrum}

Interesting configurations of $(-2)$--spheres in $4$-manifolds are obtained from vanishing cycles of isolated hypersurface singularities (IHS). Our main result (Theorem \ref{theorem:spin_weights}) gives a formula for the spin number of such configurations arising from a weighted-homogeneous IHS.

We first recall that an \textit{isolated hypersurface singularity} (in $3$ variables $x_1 ,x_2 , x_3$) is a holomorphic function germ $f : (\mathbb{C}^3, 0 ) \to (\mathbb{C},0)$ with an isolated critical point at $0 \in \mathbb{C}^3$. The singularity $f$ has an associated local \textit{Milnor fiber} $M^4 = M_{\varepsilon , t} = B_\varepsilon ( \mathbb{C}^3 ) \cap f^{-1} (t)$, obtained after making choices of constants $0 < \varepsilon \ll 1$, $0 < \delta \ll_{\varepsilon} 1$ and $0 < |t| \leq \delta$. Associated to a ``Morsification'' of $f$ and ``vanishing paths'' for the Morsification, there is a corresponding configuration of $(-2)$--spheres $S_1 , \ldots , S_\mu \subset M$ known as \textit{vanishing cycles}, which does depend on the choice of Morsification and paths. (Here $\mu$ is the Milnor number of $f$ \cite{milnor}.) 
As $t$ varies, the manifolds $M_{\varepsilon , t}$ form a bundle over $B_\delta ( \mathbb{C})\setminus 0$ known as the local \textit{Milnor fibration} of $f$. Correspondingly, there is a diffeomorphism $h : M \to M$ (fixing a neighborhood of the boundary and well-defined up to isotopies fixing this neighborhood) which is obtained as the monodromy of the local Milnor fibration around the positive loop around $0$ in the base. We refer to $h$ as the \textit{total monodromy} of $f$. Up to isotopies, we have $h = \tau_{S_1} \cdots \tau_{S_\mu }$. (See \S \ref{subsubsection:milnor} or \cite{AGV,milnor} for more details.)

\begin{definition}
For an IHS $f : (\mathbb{C}^3, 0 ) \to (\mathbb{C},0)$ whose total monodromy $h$ has finite order $d>0$ when acting on $H_2 (M , \mathbb{R})$, the \textit{spin number} of $f$ is defined as
\[
\Delta (f) = \Delta_{M} ( \underbrace{S_1, \ldots , S_\mu , \ldots , S_1 , \ldots , S_\mu}_{d \, \, \text{times}}).
\]
By \cite[Proposition 2.12]{KLMME3}, it follows that $\Delta(f)$ is independent of the choices of Morsification or paths.
\end{definition}

Our main result (Theorem \ref{theorem:spin_weights}) gives a formula for $\Delta (f)$ when $f$ is a \textit{weighted homogeneous} IHS. This means that there are positive integer weights $w_1 , w_2 , w_3$, normalised so that $\mathrm{gcd}(w_1 , w_2 , w_3 ) =1$, and a positive integer $d$ such that
\[
f( t^{w_1} x_1 , t^{w_1}x_2 , t^{w_3}x_3) = t^d f(x_1 , x_2 , x_3 ) \quad (t \in \mathbb{C}^\ast).
\]
It is well-known that the total monodromy $h$ of a weighted-homogeneous IHS has finite order acting on $H_2 (M, \mathbb{R})$ and that the order coincides with the degree $d$ at least when $b^+ (M) >0$ (see Remark \ref{remark:order}). Thus $\Delta (f)$ is defined for every weighted-homogeneous IHS. To describe our formula, introduce the following notation: for $k \in \mathbb{Z}^3$, let $a (k) := d - \sum_{i=1}^3 k_i w_i $.

\begin{theorem}\label{theorem:spin_weights}
If $f$ is a weighted-homogeneous IHS, the spin number is given by
\[
\Delta(f)=-\sum_{k\in\mathbb{Z}_{>0}^3\,:\,a(k)>0}a(k).
\]
Here the right-hand side is understood as an element of $\mathbb{Z}/2$, $\mathbb{Z}$ or $\{0\}$, according as to whether $b^+ (M)$ is greater than, equal to, or smaller than $2$; and when $b^+(M)=2$ the spin number $\Delta(f) \in \mathbb{Z}$ is defined using a canonical orientation of a maximal positive-definite subspace (see Remark \ref{remark:orientation}).
\end{theorem}

Table \ref{table:spin_numbers} in Appendix \ref{section:appendix} lists many examples of weighted-homogeneous IHS together with their spin numbers, as computed by Theorem \ref{theorem:spin_weights}.

Theorem \ref{theorem:spin_weights} exhibits a connection between the spin number and the spectrum of $f$, an invariant of an IHS of Hodge-theoretic nature which we briefly recall now. For an IHS $f$, the monodromy $T = h^\ast$ acting on $H^2 (M, \mathbb{C})$ is quasi-unipotent, i.e. its eigenvalues $\lambda$ are roots of unity. Steenbrink equips $H^{2}(M;\mathbb C)$ with a mixed Hodge structure, with a Hodge filtration $H^{2}(M;\mathbb C)=F^{0}\supset F^{1}\supset F^{2}\supset F^{3}=0$. 
The semisimple part $T_s$ of $T = T_s T_u$ preserves the Hodge filtration, so $T_s$ acts on the graded pieces $\mathrm{Gr}_F^p H_\lambda$ of each generalized eigenspace $H_\lambda = \mathrm{ker}(T_s - \lambda )$ of $T$. The \textit{spectrum} of $f$ is the multiset $\mathrm{Sp}(f)$ consisting of the rational numbers $\alpha \in (-1,2 ]$ defined as follows: for each contribution to $\mathrm{Gr}_F^p H_\lambda$ choose the unique $\alpha$ with $\lambda=e^{-2\pi i\alpha} $ and $1-p < \alpha \leq 2 - p$. See \cite{steenbrink-mixed,steenbrink-spectrum} for details. Let $\mathrm{Sp}^{-} (f)$ be the multiset of \textit{negative} spectral values.

For a weighted-homogeneous IHS, the negative spectrum $\mathrm{Sp}^- (f)$ is given by multiset $\{ - \frac{a (k)}{d}\, | \, k \in (\mathbb{Z}_{>0})^3 \, \mathrm{and} \, a(k)>0\} $ (\cite{steenbrink-spectrum,steenbrink-intersection}). Thus, Theorem \ref{theorem:spin_weights} can be interpreted as a formula for $\Delta(f)$ in terms of the negative spectral values:

\begin{corollary}\label{corollary:spectrum}
If $f$ is a weighted-homogeneous IHS, the spin number is given by 
\[
\Delta(f) = d\cdot \sum_{\alpha \in \mathrm{Sp}^{-} (f) } \alpha
\]
where the right-hand side is understood as in Theorem \ref{theorem:spin_weights}.
\end{corollary}

This identity suggests the following:

\begin{conjecture}\label{conjecture:spectrum}
For an arbitrary IHS whose total monodromy has finite order $d>0$ on $H_2 (M, \mathbb{R})$, the formula from Corollary \ref{corollary:spectrum} also holds. \end{conjecture}

A remarkable aspect of Conjecture \ref{conjecture:spectrum} is that $\Delta(f)$ is of a topological nature whereas $d\cdot \sum_{\alpha \in \mathrm{Sp}^{-} (f) } \alpha$ is Hodge-theoretic. At least when $b_1 (\partial M )=0$, this is consistent with a conjecture of Némethi--Mendris \cite{nemethi-mendris} by which both quantities should only depend on the homeomorphism type of the $3$-manifold $\partial M$. 

We also note that Conjecture \ref{conjecture:spectrum} is true if $b^+ (M) =0$ (since then $\mathrm{Sp}^- (f) = \emptyset$). In the case $b^+ (M)=2$, additional evidence for Conjecture \ref{conjecture:spectrum} is obtained by inspecting the general bounds that the two quantities satisfy. On the one hand, recall that $\Delta(f)$ is the Toledo invariant of an orbifold surface representation $\rho : \pi_1^{orb} (\Sigma_n )\to O^+ (2, b^- (V))$ with $n = \mu d$ (see Remark \ref{toledo}). Thus, if $\Sigma_n$ is a hyperbolic orbifold (i.e. $\chi^{orb}(\Sigma_n) < 0$) we have a Milnor--Wood inequality (\cite{wienhard})
\[
|\Delta(f)|=|\tau_\rho | \leq - \chi^{orb} (\Sigma_n ) = \frac{\mu d}{2}  -2.
\]
The same bound can also be established for $d\cdot \sum_{\alpha \in \mathrm{Sp}^{-} (f) } \alpha$, as follows. First, we have the identity $ b^+ (M) =\# \mathrm{Sp}^- (f)$ (see Appendix \ref{section:appendix}). By \cite[Theorem 3 (2)]{kollar-nemethi} we have the bound $\mu \geq 2b^+ (M) + 2 b_0 (M) +1 \geq 2b^+ (M) +1$.
All combined we have, when $\mu \geq 7$, that
\[
|d\cdot \sum_{\alpha \in \mathrm{Sp}^{-} (f) } \alpha | <  (b^+(M)/2) d  \leq ( \frac{\mu -1} {4} ) d \leq (\frac{\mu}{2} -2)d\leq  \frac{\mu d}{2} -2 .
\]

\subsection{Topological applications}

We conclude discussing some topological applications to constructions of exotic diffeomorphisms of $4$-manifolds, based on Theorem \ref{theorem:spin_weights} and the following Seiberg--Witten theoretic result established in our previous work:
\begin{theorem}[\cite{KLMME3}]\label{thm:KLMME}
Let $(X, \mathfrak{s})$ be a closed smooth spin-c $4$-manifold. 
Let $S_{1},\cdots, S_n$ be a collection of smoothly embedded $(-2)$--spheres in $X$. Assume all of the following hold:
\begin{itemize}
\item $X$ is simply-connected.
    \item $d(\mathfrak{s}) := \frac{1}{4} (c_1 (\mathfrak{s} )^2 - 2 \chi (X) - 3 \sigma (X) )=0$ and the Seiberg--Witten invariant $SW(X,\mathfrak{s})$ is odd.
    \item $S_i$ pairs trivially with $c_{1}(\mathfrak{s})$, i.e $ c_1(\mathfrak{s})\cdot S_i =0$.
    \item Both $c_{1}(\mathfrak{s})$ and $\sigma(X)$ are divisible by $32$.
\end{itemize}
If $\Delta_X (S_1,\cdots, S_{n})\neq 0\,  \mathrm{mod}  \, 2$ then the composition of Dehn twists $\tau_{S_1}\cdots \tau_{S_n}$ is not smoothly isotopic to the identity map on $X$.
\end{theorem}

In \cite{KLMME3} we gave examples of simply-connected elliptic surfaces $X$ with exotic diffeomorphisms given by compositions of Dehn twists, by constructing embeddings of Milnor fibers of exceptional unimodal singularities in elliptic surfaces considering Dehn twists on configurations of vanishing cycles. Generalizing this approach, we give a construction of exotic diffeomorphisms of complex surfaces of general type:

\begin{corollary}\label{corollary:embedding1}
Let $f : (\mathbb{C}^3 , 0 ) \to ( \mathbb{C},0)$ be an IHS whose monodromy $h$ has finite order $d$ on $H^2 (M , \mathbb{R})$ and the link $Y^3 = \partial M$ has  $b_1 (Y) =0$. Suppose $\Delta(f) \neq 0$ mod $2$. Then there exist infinitely-many non-homeomorphic simply-connected closed complex surfaces $X$ of general type with an embedding $M \hookrightarrow X$ of the Milnor fiber of $f$, such that the extension of $h^d = (\tau_{S_1} \cdots \tau_{S_\mu})^d$ by the identity is an exotic diffeomorphism of $X$.\end{corollary}



When $f$ is a weighted-homogeneous IHS then the diffeomorphism $h^d$ is isotopic to the \textit{Seifert-fibered Dehn twist} $\tau_Y$ on $X$ along the Seifert-fibered $3$-manifold $Y = \partial M \subset X$ (\cite[Proposition 2.14]{KLMME1}), so Corollary \ref{corollary:embedding1} gives new exotic Seifert-fibered Dehn twists in that case. For previously known examples of exotic Seifert-fibered Dehn twists see \cite{KMT,KPT,KLMME1,miyazawa,KLMME2,KLMME3}. 

Corollary \ref{corollary:embedding1} is established by constructing embeddings of $M$ in high degree non-singular hypersurfaces in small weighed projective spaces such as $\mathbb{P}(1,5,1,1)$. See Proposition \ref{proposition:embedding} for details. The assumption $b_1 (Y) =0$ guarantees that the spin number of the sphere configuration in $M$ agrees with the spin number in $X$. For the latter to hold when $b_1 (Y) >0$, the complement $X \setminus M$ must satisfy an additional homological condition (``non-degeneracy'' in the sense of Definition \ref{definition:non-degenerate}). We can also construct embeddings satisfying this condition, and thus provide the first examples of exotic Seifert-fibered Dehn twists along $3$-manifolds $Y$ with $b_1 (Y) >0$: 



\begin{corollary}\label{corollary:embedding2}
Let $f : (\mathbb{C}^3 , 0 ) \to ( \mathbb{C},0)$ be an isolated hypersurface singularity which is homogeneous (i.e. $w_1=w_2=w_3=1$) of degree $d>0$, and suppose $d \equiv 6$ mod $8$. (The link $Y^3 = \partial M$ has $b_1 (Y)>0$.) Then there exist infinitely-many non-homeomorphic simply-connected closed symplectic $4$-manifolds $X$ with a smooth embedding $M \hookrightarrow X$ of the Milnor fiber of $f$ such that the Seifert-fibered Dehn twist on $Y = \partial M$ is an exotic diffeomorphism of $X$.
\end{corollary}


\subsection{Outline and Comments}

\S \ref{section:spin} discusses background material related to the lattice-theoretic definition of the spin number and its extension to isolated hypersurface singularities. 

\S \ref{section:AG} discusses background material on the compactification of Milnor fibers of weighted-homogeneous IHS by taking closures in weighted projective spaces, which are well-known (\cite{dolgachev,steenbrink-intersection}). The main result we discuss here is the description of the holomorphic $2$-forms on the compactified Milnor fibers in terms of residues, due to Steenbrink \cite{steenbrink-intersection}. For our purposes, we need to establish some mild generalisations of Steenbrink's results that hold when the Milnor fibers acquire singularities. Overall, the material in this section is probably standard algebraic geometry, but we have made our best attempt to make the exposition suitable for a topologist reader.

\S \ref{section:weights} establishes Theorem \ref{theorem:spin_weights} using the algebro-geometric results from \S \ref{section:AG}. For this we consider the compactified Milnor fibers associated to morsifications $f_\eta = f + \sum_{i=1}^3 \eta_i x_i$ of the singularity. In \S \ref{section:AG} we construct a frame of maximal positive-definite subspaces in $H^2$ of the compactified Milnor fibers, varying continuously over the Morsification space of all $\eta$'s. For generic values of $\eta$, the variation of the frames along the Milnor fibers of $f_\eta$ is directly related to the spin number $\Delta(f)$; whereas for $\eta=0$ the variation of the frames is quite simple and leads to the formula in terms of the negative spectral numbers.

 \S \ref{section:examples} discusses new examples of geometric constructions of $4$-manifolds with configurations of $(-2)$--spheres in them, in order to illustrate the topological applications of Theorem \ref{theorem:spin_weights}. Corollaries \ref{corollary:embedding1}-\ref{corollary:embedding2} are proved there.
 
Finally, Appendix \ref{section:appendix} contains Table \ref{table:spin_numbers}, that records calculations of spin numbers of several singularities obtained from Theorem \ref{theorem:spin_weights}.

\subsection*{AI Disclosure} The author used GPT-6.2 to perform the calculations recorded in Table \ref{table:spin_numbers}, as well as for basic literature searches.

\section{The spin number}\label{section:spin}

\subsection{The spin number} 

We recall here the definition of the spin number, closely following the lattice-theoretic definition in \cite[Definition 2.3]{KLMME3}. This is the definition we will use for the rest of the paper, but it is equivalent to the earlier Definition \ref{definition:spinnumber_AT} by \cite[Corollary 2.14]{KLMME3}.

Let $V$ be a vector space over $\mathbb{R}$ equipped with a non-degenerate quadratic form, and let $b^+(V)$ denote the dimension of its positive eigenspace. Let $s_1 , \ldots , s_n \in V/\pm$ be elements with square $-2$. Let $R_{s_i}$ be the isometric involution of $V$ given by a reflection across $s_i$ (that is, $R_{s_i} (v) = v + (v\cdot s_i )s_i$ for $v \in V$). We suppose that $R_{s_n} \circ \cdots \circ R_{s_1} = \mathrm{Id}_V $.

\begin{definition}\label{definition:spinnumber}
Suppose that $R_{s_n} \circ \cdots \circ R_{s_1} = \mathrm{Id}_V $. The \textit{spin number} of the ordered collection $s_1 , \ldots , s_n$ is the element
\[
\Delta_{V}(s_1 , \ldots , s_n ) \in \begin{cases}
0 &  \text{if} \quad b^+ (V) < 2\\
\mathbb{Z} & \text{if} \quad b^+ (V) =2\\
\mathbb{Z}/2 & \text{if} \quad b^+ (V) >2 
\end{cases}
\]
defined as follows. 

First, let $\mathcal{E}(V)$ denote the space of ``maximal positive-definite frames'' $e$ in $V$: linear injections $e : \mathbb{R}^{b^+(V)} \to V$ such that $\mathrm{Im}(e)$ is a positive-definite subspace for the quadratic form on $V$. Fix any $e_0 \in \mathcal{E}(V)$. The map given by reparametrisation of $e_0$ induces a homotopy equivalence from the orthogonal group $O(b^+ (V)) \xrightarrow{\sim} \mathcal{E}(V)$. Let $\mathcal{E}(V, s_i ) \subset \mathcal{E}(V)$ be the subspace of embeddings whose image is orthogonal to $s_i$. 

Let $e_{i} = R_{s_i} \circ \cdots \circ R_{s_1} (e_0 )$ for $i =0 , 1 , \ldots , n$. We have $e_0 = e_n$ since $R_{s_n} \circ \cdots \circ R_{s_1} = \mathrm{Id}_V $. For each $i =1 , \ldots , n$ we construct a path $\Gamma_i$ in $\mathcal{E}(V)$ from $e_{i-1}$ to $e_{i}$ as follows. Let $\gamma_i$ denote any path from $e_{i-1}$ to $\mathcal{E}_i (V, s_i )$, and consider the reflected path $R_{s_i} (\gamma_i )$ from $e_i$ to $\gamma_i (1)$. Take $\Gamma_i$ to be the concatenation of the path $\gamma_i$ with the reversed path $\overline{R_{s_i} (\gamma_i )}$. The concatenation of the paths $\Gamma_1 , \Gamma_2 , \ldots , \Gamma_n$ gives a loop in $\mathcal{E}(V)$ based at $e_0 = e_n$. Using the homotopy equivalence $O(b^+ (V)) \xrightarrow{\sim} \mathcal{E}(V)$ this induces an element in 
\[\pi_1 ( O(b^+ (V), \mathrm{Id} ) = \begin{cases}
0 &  \text{if} \quad b^+ (V) < 2\\
\mathbb{Z} & \text{if} \quad b^+ (V) =2\\
\mathbb{Z}/2 & \text{if} \quad b^+ (V) >2 
\end{cases},
\]
which we call the spin number $\Delta_V (s_1 , \ldots , s_n )$. This does not depend on the choices of paths \cite[Lemma 2.4]{KLMME3}. When $b^+ (V) \neq 2$, it does not depend either on the choice of $e_0$. When $b^+ (V)=2$ the choice of $e_0$ matters only through the orientation that $e_0 $ induces on a maximal positive-definite subspace of of $V$. Thus, in the case $b^+(V)=2$ we make a further choice of an \textit{orientation} of a maximal positive-definite subspace of $V$, which then fixes the isomorphism $\pi_1 ( O (b^+(V) , \mathrm{Id} )\cong \mathbb{Z}$ and allows us to define $\Delta_V (s_1 , \ldots , s_n ) \in \mathbb{Z}$. (Note that reversing the orientation changes the sign of $\Delta_V (s_1 , \ldots , s_n )$.)

\end{definition}

In what follows, we shall need the following criterion for ``detecting'' the homotopy class of the path $\Gamma_i$. Let $\pi_{s_i} : V \to \langle s_i \rangle^{\perp} \subset V$ denote the projection to the orthogonal complement of $s_i$,
\[
\pi_{s_i} (v) = v + \frac{(v\cdot s_i )}{2} s_i .
\]
Observe that $\pi_{s_i} (e_{i-1}) = \pi_{s_i} (e_i )$, and hence $\pi_{s_i} ( \Gamma_i )$ defines a loop in $\mathcal{E}(V)$ (contained in the subspace $\mathcal{E}_i (V)$) based at this point.

\begin{lemma}\label{lemma:detection}
Let $\Gamma_{i}^\prime$ be a path in $\mathcal{E}(V)$ from $e_{i-1}$ to $e_i$. Then the path $\Gamma_i^\prime$ is homotopic to $\Gamma_i$ relative to the endpoints if and only if the loop $\pi_{s_i} (\Gamma_i^\prime )$ is null-homotopic in $\mathcal{E}(V)$ as a free loop.
\end{lemma}
\begin{proof}
We have $\pi_{s_i} ( \Gamma_i ) = \pi_{s_i} ( \overline{R_{s_i} (\gamma_i )} \circ \gamma_i ) = \overline{\pi_{s_i} ( \gamma_i  )} \circ \pi_{s_i} ( \gamma_i )$, which is thus a null-homotopic loop relative to the basepoint $\pi_{s_i} (e_{i-1}) = \pi_{s_i} (e_i )$. 

If $\Gamma_i^\prime$ is another path in $\mathcal{E}(V)$ from $e_{i-1}$ from $e_i$, then $\Gamma_i^\prime$ is homotopic to $\Gamma_{i}$ relative to the endpoints if and only if the loop $\overline{\Gamma_{i}}\circ \Gamma_{i}^\prime$ is null-homotopic relative to the basepoint $e_{i-1}$. The projection $\pi_{s_i}$ induces a based homotopy equivalence $\pi_{s_i} : ( \mathcal{E}(V), e_{i-1}) \xrightarrow{\simeq} (\mathcal{E} (V) , \pi_{s_i} (e_{i-1} ) )$. Thus, the loop $\overline{\Gamma_{i}}\circ \Gamma_{i}^\prime$ is null-homotopic relative to the basepoint $e_{i-1}$ if and only if the loop $\overline{\pi_{s_i} ( \Gamma_{i}) }\circ \pi_{s_i} (\Gamma_{i}^\prime )$ is null-homotopic relative to the basepoint $\pi_{s_i} (e_{i-1}) = \pi_{s_i} (e_i )$. Both $\pi_{s_i} ( \Gamma_{i})$ and $\pi_{s_i} ( \Gamma_{i}^\prime)$ are loops in $\mathcal{E}(V)$ based at $\pi_{s_i} (e_{i-1}) = \pi_{s_i} (e_i )$, and $\pi_{s_i} ( \Gamma_{i})$ is null-homotopic as a based loop as explained above. Thus, the loop $\overline{\pi_{s_i} ( \Gamma_{i}) }\circ \pi_{s_i} (\Gamma_{i}^\prime )$ is null-homotopic as a based loop if and only if the loop $\pi_{s_i} (\Gamma_{i}^\prime )$ is null-homotopic as a based loop. Finally, note that $\pi_1 ( \mathcal{E}(V), \pi_i ( e_{i-1} ) ) \to H_1 ( \mathcal{E}(V) , \mathbb{Z} )$ is injective, and thus $\pi_{s_i} (\Gamma_{i}^\prime )$ is null-homotopic as a based loop if and only if it is null-homotopic as a free loop. This completes the proof.
\end{proof}

\subsection{Milnor fibration of an isolated hypersurface singularity}\label{subsubsection:milnor}

Let $f : (\mathbb{C}^3 , 0 ) \to (\mathbb{C}, 0 )$ be a germ of holomorphic function with an isolated critical point at $0 \in \mathbb{C}^3$. We will refer to $f$ or $f^{-1}(0)$ as an \textit{isolated hypersurface singularity}. We will assign a spin number $\Delta (f)$ to $f$ using Definition \ref{definition:spinnumber}. 

Before, we recall background material on the (local) Milnor fibration of $f$ and its Morsification. See \cite[Chapter 2]{AGV} for a detailed discussion on this.

\subsubsection{Milnor fibration}

We first recall the Milnor fibration of $f$. Choose $\varepsilon >0$ so small that $f^{-1}(0)$ intersects the sphere $S_{\varepsilon^\prime} (\mathbb{C}^3 )$ transversely for all $0 < \varepsilon^\prime \leq \varepsilon$. The $3$-manifold $Y = f^{-1}(0) \cap S_\varepsilon (\mathbb{C}^3)$ is known as the \textit{link} of the singularity. Next, choose $\delta = \delta ( \varepsilon ) >0$ so small that for all $t \in \mathbb{C}$ with $|t|\leq \delta$ we have that $f^{-1}(t) \cap S_\varepsilon ( \mathbb{C}^3 )$ is a transverse intersection. The mapping 
\begin{align}
f^{-1} ( B_\delta (\mathbb{C})  ) \cap B_\varepsilon (\mathbb{C}^3 ) \xrightarrow{f} B_\delta (\mathbb{C}) \label{Milnorfibration}
\end{align}
is known as the \textit{(local) Milnor fibration} of $f$, and it is a smooth fiber bundle over $B_\delta (\mathbb{C} ) \setminus \{0\} \subset B_\delta (\mathbb{C} )$. (Here $B_\varepsilon (\mathbb{C}^3$) denotes the compact $\varepsilon$-ball, and similarly for $B_\delta ( \mathbb{C})$.) The fiber of (\ref{Milnorfibration}) over $t \in B_\delta (\mathbb{C} )\setminus \{ 0\}$ is denoted $M_{\varepsilon , t}$ and called the \textit{(local) Milnor fiber} of $f$ over $t$. 

\subsubsection{Morsification}

Consider next a perturbation of $f$, for simplicity of the form 
\[
f_\eta = f + \eta_1 x_1 + \eta_2 x_2 + \eta_3 x_3,
\]
with $\eta \in \mathbb{C}^3$. Then there exists $\rho = \rho(\varepsilon , \delta )>0$ so small that for all $\eta \in \mathbb{C}^3$ with $|\eta|\leq \rho$ and all $t\in \mathbb{C}$ with $|t|\leq \delta$ the intersection $f_\eta^{-1} (t) \cap S_\varepsilon (\mathbb{C}^3)$ is transverse and all critical points $c$ of $f_\eta$ in $B_\varepsilon (\mathbb{C}^3)$ have $| f_\eta (c) | < \delta$. Furthermore, for a generic choice of $\eta$ with $0 < |\eta|\leq \rho$, the function $f_\eta$ has only \textit{non-degenerate} critical points in $B_\varepsilon ( \mathbb{C}^3)$ with distinct critical values $t_1 , \ldots , t_\mu$. For such generic $\eta$, the \textit{(local) Morsification} of $f$ is the map 
\begin{align}
f_\eta^{-1} ( B_\delta (\mathbb{C})  ) \cap B_\varepsilon (\mathbb{C}^3 ) \xrightarrow{f_\eta } B_\delta (\mathbb{C}), \label{Morsification}
\end{align}
which is a smooth fiber bundle over the complement of the critical values $\{t_1 , \ldots , t_\mu \} \subset B_\delta (\mathbb{C})$. The number $\mu\in \mathbb{Z}_{>0}$ is the \textit{Milnor number} of $f$ \cite{milnor}.\\

The Milnor fibration and its Morsification can be related as follows. Let $\Sigma \subset B_\delta (\mathbb{C} ) \times B_\rho (\mathbb{C}^3) $ denote the \textit{(local) discriminant locus} defined as the subset of pairs $(t , \eta )$ where $f_\eta $ has a critical point in $B_\varepsilon ( \mathbb{C}^3)$ with critical value $t$. Let $g : \mathbb{C}^3 \times \mathbb{C}^3 \to \mathbb{C} \times \mathbb{C}^3$ be $g (x , \eta ) = (f_\eta (x) , \eta )$. Then the mapping
\begin{align}
g^{-1} ( B_\delta (\mathbb{C} ) \times B_\rho ( \mathbb{C}^3 ))  \cap  ( B_\varepsilon ( \mathbb{C}^3 ) \times B_\rho (\mathbb{C}^3) ) \xrightarrow{g} B_\delta (\mathbb{C} ) \times B_\rho (\mathbb{C}^3)\label{deformation}
\end{align}
is a smooth fiber bundle over $B_\delta (\mathbb{C} ) \times B_\rho (\mathbb{C}^3) \setminus \Sigma \subset B_\delta (\mathbb{C} ) \times B_\rho (\mathbb{C}^3)$. Observe that (\ref{deformation}) restricts to the local Milnor fibration (\ref{Milnorfibration}) over $\eta = 0$, and to the Morsification (\ref{Morsification}) over a generic $\eta$.

For $(t,\eta ) \in B_\delta (\mathbb{C} ) \times B_\rho (\mathbb{C}^3) \setminus \Sigma \subset B_\delta (\mathbb{C} ) \times B_\rho (\mathbb{C}^3)$, we denote the fiber of (\ref{deformation}) over $(t,\eta)$ as $M_{\varepsilon , t , \eta }$. Since $\Sigma$ is a complex subvariety, then $B_\delta (\mathbb{C} ) \times B_\rho (\mathbb{C}^3) \setminus \Sigma$ is connected. In particular, it follows that $M_{\varepsilon , t, \eta}$ is diffeomorphic to the local Milnor fibers of $f$. Henceforth, we refer to $M_{\varepsilon, t , \eta}$ as Milnor fibers as well.
Note also that, since $\Sigma$ is disjoint from $(\partial B_\delta (\mathbb{C} )) \times B_\rho (\mathbb{C}^3)$, then the monodromy diffeomorphisms obtained by traveling around $\partial B_\delta (\mathbb{C} )$ in either (\ref{Milnorfibration}) or (\ref{Morsification}) are isotopic diffeomorphisms.

\subsubsection{Vanishing spheres}

We also briefly recall the notion of vanishing spheres. For $f_\eta$ as in (\ref{Morsification}), choose a regular value $t_0 \in \partial B_\delta (\mathbb{C} )$ and let $M = M_{\varepsilon , t_0 , \eta}$ be the corresponding Milnor fiber. 

Choose an ordering of the critical values $t_1 , \ldots , t_\mu$. Choose an ordered collection of smooth embeddings $\gamma_i  : [0,1]\to B_\delta (\mathbb{C} )$, for $i = 1, \ldots , \mu$, such that $\gamma_i (s) $ goes from $\gamma_i (s=0) = t_0$ to $\gamma_i (s=1) = t_i$ whose images are disjoint except at $t_0$, and the derivatives $\gamma_{1}^\prime (0) , \ldots , \gamma_{\mu}^\prime (0)$ at $s=0$ are distinct and ordered by decreasing angle with the counterclockwise direction of the boundary $\partial B_\delta (\mathbb{C})$. We call the ordered collection $(\gamma_1 , \ldots , \gamma_\mu )$ a \textit{distinguished basis of vanishing paths}. For each $i=1 , \ldots , \mu$, we obtain a closed loop $\ell_i$ in $B_\delta ( \mathbb{C} ) \setminus \{ t_1 , \ldots , t_\mu\}$ based at $t_0$ by travelling $\gamma_i$ starting at $t_0$, just before arriving at $t_i$ instead turning around $t_i$ once counterclockwise, and then travelling back to $t_0$ along $\gamma_i$ backwards. 

Each $\gamma_i$ can then be used to parallel transport the vanishing sphere of the critical point corresponding to $t_i$ to a vanishing $2$-dimensional sphere $S_i$ in the Milnor fiber $M$. We call the ordered collection $(S_1 , \ldots , S_n )$ a \textit{distinguished basis of vanishing spheres} in $M$. Since the based loop at $t_0$ in $B_\delta ( \mathbb{C} ) \setminus \{ t_1 , \ldots , t_\mu\}$ given by the counterclokwise loop $\partial B_\delta ( \mathbb{C} )$ is homotopic to the composition of loops $\ell_1 \circ \cdots \circ \ell_\mu$ (read from right to left), we see that the monodromy along $\partial B_\delta (\mathbb{C} )$ in (\ref{Morsification}) equals the composition $h_1 \circ \cdots \circ h_\mu$ in the smooth mapping class group of $M$, where $h_i$ denotes the monodromy $h_i$ along the closed loop $\ell_i$. Since the monodromy diffeomorphism $h_i$ corresponds to a non-degenerate critical point then $h_i = \tau_{S_i}$ is the Dehn twist on the vanishing sphere $S_i$. Thus, the monodromy along $\partial B_\delta (\mathbb{C} )$ in (\ref{Morsification}) factors as the product of Dehn twists 
\[
\tau_{S_1} \cdots \tau_{S_\mu}
\]
in the smooth mapping class group of $M$.

It is well-known that a different choice of distinguished basis of vanishing paths leads to another distinguished basis of vanishing spheres which differs from the original by an operation sometimes called \textit{mutation}; see \cite[\S 2.5.1]{KLMME3}.

\subsection{The spin number of an isolated hypersurface singularity}

We now define the spin number of an isolated hypersurface singularity. First, we introduce some convenient notation:
\begin{definition}\label{definition:bar}
If $M$ is a compact oriented $4$-manifold with boundary, let $\overline{H}^2 (M,\mathbb{R})$ denote the subspace of $H^2 (M ,\mathbb{R} )$ given by
\[
\overline{H}^2 ( M , \mathbb{R}) = \mathrm{Ker}\big( H^2( M , \mathbb{R} ) \to H^2 ( \partial M , \mathbb{R} )\big) .
\]
\end{definition}
We also have a natural identification of $\overline{H}^2 (M,\mathbb{R})$ with the quotient of $H^2 (M , \partial M , \mathbb{R} )$ by the kernel of the Poincaré pairing on this space. Thus, $\overline{H}^2 (M,\mathbb{R})$ is equipped with a non-degenerate quadratic form.

Let $f : (\mathbb{C}^3 , 0 ) \to (\mathbb{C}, 0 )$ be a germ of holomorphic function with an isolated critical point at $0 \in \mathbb{C}^3$. Let $M$ denote the fiber lying over a regular value $t_0 \in \partial B_\delta ( \mathbb{C} )$ of (\ref{Morsification}). 

\begin{definition}\label{definition:spinf}
Suppose that the monodromy around $\partial B_\delta ( \mathbb{C} )$ in (\ref{Milnorfibration}) has finite order $d \in \mathbb{Z}_{>0}$ acting on $H^2 (M , \mathbb{R} )$. Choose a distinguished basis of vanishing spheres $S_1 , \ldots , S_\mu \subset M$. For $i =1 , \ldots, \mu$, let $s_i \in \overline{H}^2 (M, \mathbb{R} )$ denote the image of the class $PD([S_i]) \in H^2 (M  ,\partial M, \mathbb{R})$, where $[S_i] \in H_2 (M , \mathbb{R} )$ denotes the fundamental class of the sphere $S_i$ (for any choice of orientation). Thus, $s_i^2 =-2$ and $R_{s_n} \circ \cdots \circ R_{s_1} = \mathrm{Id}_{\overline{H}^2 (M , \mathbb{R})}$. Define the \textit{spin number} $\Delta (f) $ of $f : ( \mathbb{C}^3, 0 ) \to (\mathbb{C} , 0 )$ by
\[
\Delta (f ) := \Delta_{\overline{H}^2 (M, \mathbb{R} )} (\underbrace{s_1 , \ldots , s_\mu   \, , \ldots ,\,  s_1 , \ldots , s_\mu }_{d \text{ times }} ) \in \begin{cases}
0 &  \text{if} \quad b^+ (M) < 2\\
\mathbb{Z} & \text{if} \quad b^+ (M) =2\\
\mathbb{Z}/2 & \text{if} \quad b^+ (M) >2 
\end{cases}.
\]
By \cite[Proposition 2.12]{KLMME3} the spin number is invariant under mutation, and hence $\Delta (f)$ is independent of the chosen distinguished basis $S_1 , \ldots , S_\mu \subset M$.

Again, in the case $b^+(M)=2$ we need to make a further choice of orientation of a maximal positive-definite subspace in $\overline{H}^2(M,\mathbb{R})$ for the spin number to be defined. In the case of weighted-homogeneous singularities, we will see that there will be a preferred orientation to choose (see Remark \ref{remark:orientation}).
\end{definition}

\section{Compactifications of Milnor fibers of weighted-homogeneous isolated hypersurface singularities}\label{section:AG}

Consider now a polynomial $f : (\mathbb{C}^3 , 0 ) \to ( \mathbb{C} , 0)$ in three variables $x_1 , x_2 , x_3$ with an isolated critical point at $0 \in \mathbb{C}^3$. We assume $f$ is weighted-homogeneous, meaning that there are positive integers $w_1 , w_2 , w_3 ,d   \in \mathbb{Z}_{>0} $ such that 
\[
f(\lambda^{w_1} x_1 , \lambda^{w_2} x_2 , \lambda^{w_3} x_3 ) = \lambda^d f (  x_1 , x_2 , x_3 ).
\]
After normalization, we may and do assume that $\gcd (w_1 , w_2 , w_3 ) =1$. We refer to $f$ or $f^{-1}(0)$ as a \textit{weighted-homogeneous} isolated hypersurface singularity. We refer to $w_1 , w_2 , w_3 \in \mathbb{Z}_{>0}$ as the \textit{weights} of the variables $x_1 , x_2 , x_3$, and to $d\in \mathbb{Z}_{>0}$ as the \textit{degree} of $f$. 

\begin{remark}\label{remark:order}
It is known that $d$ typically agrees with the order of the monodromy of the Milnor fibration (\ref{Milnorfibration}) of $f$ acting on the cohomology $H^2 (M,\mathbb{Z})$ of a local Milnor fiber $M$. For our purposes, it suffices to know that this holds whenever $b^+ (M)>0$. This can be shown by noting that \cite[Theorem~2]{steenbrink-intersection} implies that $w_1 + w_2 + w_3 <d$ when $b^+ (M) >0$. This and \cite[Theorem~4]{milnor-orlik} can be used to show that the the order of monodromy on $H^2 (M,\mathbb{Z})$ is $d$. (There are exceptions when $b^+(M) =0$: for example the $A_2$ singularity $f = x_1^2 + x_1^2 + x_3^3$ is weighted homogeneous for weights $w_1 = w_2=1$, $w_3 =2$, which give $d=6$, but the monodromy order happens to be $3$.)

\end{remark}

For a weighted-homogeneous polynomial of degree $d$ such as $f$, we have a weighted analogue of the ``Euler identity'', which we shall use later and mention here:
\begin{align}
d\cdot f = \sum_{j=1}^3 w_j \cdot x_j \frac{\partial f}{\partial x_j}. \label{Euler}
\end{align}
From this we see that $f$ has no more critical points beyond $0 \in \mathbb{C}^3$.


For a weighted-homogeneous singularity, there are various natural globalizations (i.e. fiberwise compactifications) of the local Milnor fibration of $f$ (considered e.g. in \cite{steenbrink-intersection} or \cite[\S 3.5.4]{dolgachev}) and of the associated fibrations (\ref{Milnorfibration}-\ref{Morsification}-\ref{deformation}). We shall use these to describe an explicit basis of a maximal positive-definite subspace in the cohomology of the local Milnor fiber of $f$ in terms of holomorphic differential $2$-forms on a suitable globalization of the Milnor fiber. The main results we discuss in this direction were essentially obtained by Steenbrink \cite{steenbrink-intersection}, and this section is mostly a self-contained exposition of those results from our own viewpoint with various generalizations needed for our later purposes.



\subsection{Compactification of Milnor fibers}

In what follows, we assume some familiarity with weighted-projective spaces and hypersurfaces in them. We refer to \cite{dolgachev,fletcher} for a detailed treatment.

Let $P  = \mathbb{P}(1, w_1 , w_2 , w_3 )$ denote the \textit{weighted complex projective $3$-space} with weights $w_0 = 1 , w_1 , w_2 , w_3$. This is the complex analytic space arising as the quotient of $\mathbb{C}^4 \setminus 0$ by the $\mathbb{C}^\ast$ action $(Z_0 , Z_1 , Z_2 , Z_3 ) \mapsto (\lambda Z_0 , \lambda^{w_1} Z_1 , \lambda^{w_2}Z_2 , \lambda^{3} Z_3 )$. We can also regard $P$ as a projective variety: namely, that associated to the graded ring $\mathbb{C}[Z_0 , Z_1 , Z_2 , Z_3 ]$, where the variables $Z_0 , Z_1 , Z_2 , Z_3$ have weights $w_0 = 1, w_1 , w_2 , w_3$ respectively. One sees that the only singularities of $P$ are finite cyclic group quotients (\cite[Proposition 1.3.3]{dolgachev}).

For each $(t, \eta ) \in \mathbb{C} \times \mathbb{C}^3$ we consider the polynomial $F_{t,\eta}$ in four variables $Z_0 , Z_1 , Z_2 , Z_3$ given by
\[
F_{t,\eta} (Z_0 , Z_1 , Z_2 , Z_3 )= f(Z_1 , Z_2 , Z_3 ) + \sum_{j=1}^3 \eta_j Z_0^{d-w_j} Z_j - tZ_0^d .
\]
Since $F_{t,\eta}$ is a weighted-homogeneous polynomial in $Z_0 , Z_1 , Z_2 , Z_3$ of degree $d$, then it defines a hypersurface $X_{t,\eta}$ in the weighted projective space $P$
\[
X_{t, \eta} = \big\{ Z_0 : Z_1 : Z_2 : Z_3 \in P \, | \, F_{t,\eta} = 0 \big\}.
\]

The open set $P \cap \{ Z_0 \neq 0\}$ is identified with affine $3$-space $\mathbb{C}^3$, whose coordinates we denote $x_1 , x_2 , x_3$, and then $X_{t,\eta} \cap \{ Z_0 \neq 0\} \subset \mathbb{C}^3$ is identified with the hypersurface $f_\eta (x_1 , x_2 , x_3 ) = t$. Thus, the local Milnor fiber $M_{\varepsilon , t , \eta}$ is naturally embedded in $X_{t,\eta}$. The subvariety $C_\infty := X_{t,\eta} \cap \{ Z_0 = 0\}$ of $P$ is a non-singular curve called the ``curve at infinity'' in $X_{t,\eta}$; it is, in fact, independent of $(t,\eta)$ as it is given by $C_\infty = \{ Z_0 = 0  \, , \, f(Z_1 , Z_2 , Z_3 ) =0\}$ (because $w_j < d$). 

Let $(X_{t , \eta})_{sing}$ and $(X_{t , \eta})_{reg} = X_{t, \eta} \setminus (X_{t , \eta})_{sing}$ denote the singular and regular loci in $X_{t,\eta}$. We refer to $(X_{t , \eta})_{sing} \cap \{ Z_0 \neq 0\} \subset \mathbb{C}^3$ as the \textit{affine} singularities of $X_{t,\eta}$, and to $(X_{t , \eta})_{sing} \cap \{ Z_0 = 0\} \subset C_\infty$ as the singularities \textit{at infinity} of $X_{t,\eta}$. The following result summarizes the basic properties of these loci:

\begin{lemma}\label{lemma:singularitiesX}
\begin{enumerate}
\item The affine singularities of $X_{t,\eta}$ coincide with the critical locus of the function $f_\eta : \mathbb{C}^3 \to \mathbb{C}$.
\item The singularities at infinity of $X_{t, \eta}$ are a finite of set of isolated finite cyclic group quotient singularities. As a subset of $C_\infty$, this locus is independent of $(t,\eta)$.
\end{enumerate}
\end{lemma}
\begin{proof}
(1) is clear from what was said above, and (2) follows by a similar argument as \cite[Theorem 3.1.6]{dolgachev}.
\end{proof}

In particular, from Lemma \ref{lemma:singularitiesX} (1) and the Euler identity (\ref{Euler}) we see that the variety $X_{t=0, \eta =0}$ only has one affine singularity, corresponding to the unique critical point of $f: \mathbb{C}^3 \to \mathbb{C}$, and that the varieties $X_{t\neq 0, \eta =0}$ have no affine singularities. The following result shows that no affine singularities of $X_{t,\eta}$ ``fly off to infinity'' as $\eta \to 0$:

\begin{lemma}\label{lemma:localisationcrit}
Choose $\varepsilon >0 $ as in \S \ref{subsubsection:milnor}. For sufficiently small $\rho>0$, all the critical points of the functions $f_\eta$ with $|\eta |\leq \rho$ are contained in the ball $B_\varepsilon ( \mathbb{C}^3)$.
\end{lemma}
\begin{proof}
Suppose, for a contradiction, that there exist sequences $\eta^{(n)} \in \mathbb{C}^3$ and $x^{(n)} \in \mathbb{C}^3$ such that $\eta^{(n)}\to 0$, $x^{(n)}$ is a critical point of $f_{\eta^{(n)}}$, and $|x^{(n)}|\geq \varepsilon$. Denoting by $\lambda \cdot x$ the weighted $\mathbb{C}^\ast$ action on $\mathbb{C}^3$, we write $x^{(n)} = \lambda^{(n)} \cdot y^{(n)}$, where $y^{(n)} \in S_\varepsilon (\mathbb{C}^3)$ and $\lambda^{(n)} \in \mathbb{R}_{\geq 1}$. 

Now use the fact that, since $f$ is weighted homogeneous of degree $d$, then the partial derivatives $\partial f / \partial x_i$ are weighted homogeneous functions of degree $d-w_i$. Thus, at 
\[
(df)_{x^{(n)}} = ((\lambda^{(n)})^{d-w_1} \frac{\partial f}{\partial x_1} (y^{(n)} ) , (\lambda^{(n)})^{d-w_2} \frac{\partial f}{\partial x_2} (y^{(n)} ) , (\lambda^{(n)})^{d-w_3} \frac{\partial f}{\partial x_3} (y^{(n)} ).
\]
Since $f$ has an isolated critical point at $0$, then on the sphere $S_\varepsilon ( \mathbb{C}^3)$ the norm of the gradient $|df|$ is bounded from below by a positive constant $c>0$. Thus, from the above identity and $\lambda^{(n)} \geq 1$ it follows that $|(df)_{x^{(n)} }| \geq c $.

On the other hand, $df_{\eta^{(n)}} = df + \eta^{(n)}_1 dx_1 + \eta^{(n)}_2 dx_2 + \eta^{(n)}_3 dx_3 $, and hence because $x^{(n)}$ is a critical point of $f_{\eta^{(n)}}$ we then have $|(df)_{x^{(n)} }| = |\eta^{(n)}|\to 0$, which is a contradiction.
\end{proof}

From now on we fix $\varepsilon, \delta = \delta(\varepsilon ), \rho = \rho(\varepsilon , \delta) >0$ as in \S\ref{subsubsection:milnor}, and with $\rho$ as in Lemma \ref{lemma:localisationcrit}. We now consider the following globalisation (\ref{deformation-global}) of the family (\ref{deformation}). Let $\mathcal{X} \subset P \times B_\delta ( \mathbb{C} ) \times B_\rho ( \mathbb{C}^3 )$ be the locus of $(Z_0 : Z_1 : Z_2 : Z_3 , t , \eta )$ such that $F_{t,\eta} (Z_0 : Z_1 : Z_2 : Z_3 ) = 0$. The natural projection
\begin{align}
\pi : \mathcal{X} \xrightarrow{(t,\eta)} B_\delta ( \mathbb{C} ) \times B_\rho ( \mathbb{C}^3 )\label{deformation-global}
\end{align}
has $\pi^{-1} (t,\eta) = X_{t, \eta}$. We can see that $\mathcal{M} := \mathcal{X} \cap \{ Z_0 \neq 0\}$ is non-singular. Restricting ( \ref{deformation-global}) to this locus yields 
\[
\mathcal{M} \to B_\delta ( \mathbb{C} ) \times B_\rho ( \mathbb{C}^3 )
\]
which is just the non-compact analogue of the family (\ref{deformation}) obtained by replacing $B_\varepsilon ( \mathbb{C}^3)$ with $\mathbb{C}^3$. However, $\mathcal{X}$ has a family of quotient singularities along $\mathcal{X} \cap \{ Z_0 = 0 \} = C_\infty \times B_\delta ( \mathbb{C} ) \times B_\rho ( \mathbb{C}^3 )$. One can perform the Hirzebruch--Jung resolution of the quotient singularities, simultaneously over all fibers, to obtain a non-singular variety $\widehat{\mathcal{X}}$ with a commuting diagram of maps
 \[
\begin{tikzcd}
\widehat{\mathcal{X}} \arrow{rr}{p} \arrow{dr}{\widehat{\pi}} &  &  \mathcal{X}   \arrow{dl}{\pi} \\
& B_\delta ( \mathbb{C} ) \times B_\rho ( \mathbb{C}^3 )  & 
\end{tikzcd}
\]
such that 
\begin{enumerate}
\item $p$ is a resolution of singularities of $\mathcal{X}$, 
\item $p$ is an isomorphism over $\mathcal{M}$,
\item $\widehat{X}_{t,\eta} := \widehat{\pi}^{-1} (t, \eta ) \xrightarrow{p} \pi^{-1} (t,\eta) = X_{t, \eta}$ is the minimal resolution of the isolated quotient singularities at infinity of $X_{t, \eta}$, for all $(t,\eta) \in B_\delta ( \mathbb{C} ) \times B_\rho ( \mathbb{C}^3 )$.
\end{enumerate}

Thus, we obtain a second globalisation of the family (\ref{deformation}),
\begin{align}
\widehat{\pi} : \widehat{\mathcal{X}} \to B_\delta ( \mathbb{C} ) \times B_\rho ( \mathbb{C}^3 )\label{deformation-global2}
\end{align}
whose fibers are $  \widehat{\pi}^{-1} (t, \eta ) = \widehat{X}_{t,\eta}$. The family (\ref{deformation-global2}) has the advantage over (\ref{deformation-global}) that the singular locus $(\widehat{X}_{t,\eta})_{sing}$ in each fiber agrees with the \textit{affine} singular locus of $X_{t, \eta}$, and the (quotient) singularities at infinity of $X_{t,\eta}$ have been replaced by their Hirzebruch--Jung resolutions in $\widehat{X}_{t,\eta}$. If $\Sigma$ denotes the local discriminant locus of (\ref{deformation}) as defined in \S \ref{subsubsection:milnor}, we immadiately obtain the following:
\begin{lemma}\label{lemma:discriminant}
(\ref{deformation-global2}) is a smooth fiber bundle over the complement of the local discriminant locus $\Sigma \subset B_\delta ( \mathbb{C} ) \times B_\rho ( \mathbb{C}^3 )$. Furthermore, the restriction of (\ref{deformation-global2}) to $\widehat{\mathcal{X}} \cap B_\varepsilon ( \mathbb{C}^3)$ is a trivial smooth fiber bundle over $B_\delta (\mathbb{C}) \times B_\rho (\mathbb{C}^3)$ (whose fibers are manifolds with boundary).
\end{lemma}
\begin{proof}
The critical points of $\widehat{\pi}$ are all contained in $\mathcal{M} \subset \widehat{\mathcal{X}}$, by Lemma \ref{lemma:singularitiesX}. By Lemma \ref{lemma:localisationcrit}, those are all contained in $B_\varepsilon ( \mathbb{C}^3 )$, and hence they lie over $\Sigma$. The result now follows from the Ehresman fibration Theorem.
\end{proof}

We refer to (\ref{deformation-global}) and (\ref{deformation-global2}) as the \textit{weighted-projective globalisation} and the \textit{simultaneous resolution globalisation} of (\ref{deformation}), respectively.

\subsection{The intersection form on the Milnor fiber from the compactification}

We now describe the intersection form on the cohomology of $M_{\varepsilon , t, \eta}$ in terms of that on $\widehat{X}_{t, \eta}$. The main results of this subsection are Proposition \ref{corollary:H^2} and Corollary \ref{corollary:H^+}.

Let $\widehat{C}_\infty \subset \widehat{X}_{t,\eta}$ denote the strict transform of $C_\infty \subset X_{t,\eta}$. We consider the \textit{non-compact Milnor fiber} $M_{t,\eta}: =\widehat{X}_{t, \eta} \setminus \widehat{C}_\infty = X_{t,\eta} \setminus C_\infty \subset \mathbb{C}^3$. We need the following result:
\begin{lemma}\label{lemma:local-global fibers}
Given $(t,\eta ) \in B_\delta (\mathbb{C}) \times B_\rho ( \mathbb{C}^3 ) $, the complement of $M_{\varepsilon , t , \eta}$ in $M_{t,\eta}$ is diffeomorphic to a product
 \[\partial M_{\varepsilon,t,\eta} \times (0 , \infty ).
 \]
\end{lemma}
\begin{proof}
For $s >0$, consider the scaling map 
\[
\delta_{s^{-1}} (x_1 , x_2 , x_3 ) = ((s^{-1})^{w_1} x_1 , (s^{-1})^{w_2}x_2 , (s^{-1})^{w_3} x_3 ).
\]
Let $s\cdot \eta := ( s^{d-w_1} \eta_1 , s^{d-w_2} \eta_2 , s^{d-w_3} \eta_3 )$. Then $\delta_{s^{-1}}$ takes $M_{ts^d , s\cdot \eta}$ to $M_{t,\eta}$. By our choice of $\varepsilon, \delta, \rho$, $M_{ts^d ,s\cdot \eta}$ intersects the sphere $S_\varepsilon ( \mathbb{C}^3 )$ transversely as long as $|ts^d |\leq \delta$ (i.e. $s\leq ( \delta/|t|)^{1/d}$) and $|s\cdot \eta | \leq \rho$. In particular, this holds when $ s\leq 1$ (since $|t|\leq \delta$ and $|\eta|\leq \rho$). 

By the previous paragraph, we obtain that $M_{t,\eta}$ meets the scaled sphere $\delta_{s^{-1}}(S_\varepsilon (\mathbb{C}^3 )$ transversely for $s\leq 1$. For $s\leq 1$, the scaled spheres 
\[
\delta_{s^{-1}}(S_\varepsilon (\mathbb{C}^3 ) = \{ x \in \mathbb{C}^3 \, | \, \sum_{j=1}^3 s^{2w_j} |x_j|^2 = \varepsilon \}
\]
are mutually disjoint and exhaust the complement of the $\varepsilon$-ball in $\mathbb{C}^3$. Thus, the smooth submanifolds $M_{t,\eta} \cap \delta_{s^{-1}}(S_\varepsilon ( \mathbb{C}^3 ))$, with $s \leq 1$, give a fiber bundle over $( 0 , 1]$ whose total space is the complement of the local Milnor fiber $M_{\varepsilon, t, \eta}$ in the non-compact Milnor fiber $M_{t, \eta}$; from this, the required diffeomorphism is obtained.
\end{proof}

In what follows we discuss some results comparing the cohomology of $M_{\varepsilon , t, \eta}$ and its compactifications $X_{t,\eta}$ and $\widehat{X}_{t, \eta}$. For the next definition, recall the notation introduced in Definition \ref{definition:bar}.

\begin{definition}\label{definition:non-degenerate}
Let $N$ be a compact oriented $4$-manifold with boundary. Say that $N$ is \textit{non-degenerate} if the map $H^2 (N, \mathbb{R}) \to H^2 (\partial N , \mathbb{R})$ vanishes.
\end{definition}

For example, if $\partial N$ is a rational homology $3$-sphere (i.e. $b_1 (\partial N) =0$) then $N$ is non-degenerate. The following equivalent characterizations of non-degeneracy of $N$ are a simple exercise in Poincaré duality: 
\begin{lemma}\label{equivalent}
For a compact oriented $4$-manifold $N$ with boundary, the following conditions are equivalent:
\begin{enumerate}
\item $N$ is non-degenerate (i.e. $H^2 (N, \mathbb{R}) \to H^2 (\partial N , \mathbb{R})$ vanishes).
\item $\overline{H}^2 (N, \mathbb{R}) = H^2 (N, \mathbb{R})$. (Hence, $H^2 (N,\mathbb{R})$ carries a natural non-degenerate quadratic form.)

\item The map $H^1( N , \mathbb{R}) \to H^1 (\partial N , \mathbb{R} )$ is surjective.
\end{enumerate}
\end{lemma}
The following is also a straightforward exercise, now using the Mayer--Vietoris long exact sequence for the decomposition of $X$ as the union of $M$ and $N$.

\begin{lemma}\label{lemma:isometry}
Let $M,N$ be compact oriented $4$-manifolds together with an orientation-reversing homeomorphism of their boundaries $\partial M \cong - \partial N$, and let $X = M \cup N$ be the closed oriented $4$-manifold obtained by their gluing. If $N$ is non-degenerate, then the inclusion maps $M \hookrightarrow X$ and $N \hookrightarrow X$ induce an isometry (with respect to the canonical non-degenerate quadratic forms)
\[
H^2 ( X, \mathbb{R} ) \cong \overline{H}^2 (M, \mathbb{R} ) \oplus H^2 (N , \mathbb{R} ).
\]
\end{lemma}

Fix $(t, \eta) \in B_\delta (\mathbb{C}) \times B_\rho ( \mathbb{C}^3 ) \setminus \Sigma$. Let $\nu ( \widehat{C}_\infty ) \subset \widehat{X}_{t, \eta}$ denote a regular neighborhood of $\widehat{C}_\infty$, which we regard as a compact oriented $4$-manifold with boundary.
\begin{lemma}\label{lemma:non-deg}
The compact $4$-manifold $N = \nu ( \widehat{C}_\infty ) \subset \widehat{X}_{t, \eta}$ is non-degenerate.
\end{lemma}
\begin{proof}
We use the standard fact (see e.g. \cite{orlik-wagreich,neumann-raymond}) that the link $Y$ of a weighted-homogeneous surface singularity is a Seifert-fibered $3$-manifold with non-trivial orbifold Euler number over a compact oriented $2$-orbifold. In the case at hand, the $2$-orbifold has underlying space $C_\infty$. 
Let $\nu ( C_\infty ) \subset X_{t,\eta}$ denote a regular neighborhood of $C_\infty$, obtained as the image of $\nu (\widehat{C}_\infty )\subset \widehat{X}_{t,\eta}$ under $\widehat{X}_{t,\eta} \to X_{t,\eta}$, and note that $Y = \partial \nu (C_\infty ) = \partial \nu ( \widehat{C}_\infty )$. The neighborhood $\nu (C_\infty)$ deformation retracts onto $C_\infty$, and the map $Y = \partial \nu (C_\infty ) \hookrightarrow \nu (C_\infty ) \simeq C_\infty$ is homotopic to the Seifert fibration. By \cite[Theorem 2.3]{furuta-steer}, using the fact that the orbifold Euler number is non-trivial, the Seifert fibration induces an isomomorphism $H^1 (C,\mathbb{R}) \cong H^1 (Y,\mathbb{R})$. Hence $H^1 (\nu (C_\infty), \mathbb{R} )\to H^1 (\partial \nu ( C_\infty ), \mathbb{R} ) $ is an isomorphism, from which it easily follows that $H^1 (\nu (\widehat{C}_\infty), \mathbb{R} )\to H^1 (\partial \nu (\widehat{C}_\infty), \mathbb{R} ) $ is surjective. Thus $N$ is non-degenerate by Lemma \ref{equivalent}.
\end{proof}

Also, $\nu ( \widehat{C}_\infty )$ deformation retracts onto $\widehat{C}_\infty$, and hence $H^2 ( \widehat{C}_\infty , \mathbb{R} ) = H^2 (\nu (\widehat{C}_\infty ) , \mathbb{R} )$.
\begin{proposition}\label{corollary:H^2}
For all $(t, \eta) \in B_\delta (\mathbb{C}) \times B_\rho ( \mathbb{C}^3 ) \setminus \Sigma$, the inclusion maps 
$M_{\varepsilon , t , \eta} \hookrightarrow \widehat{X}_{ t , \eta}$ and $\widehat{C}_\infty \hookrightarrow \widehat{X}_{  t , \eta}$ induce a canonical isometry \begin{align*}
H^2 (\widehat{X}_{t,\eta} , \mathbb{R} ) \cong \overline{H}^2 (M_{\varepsilon, t, \eta}, \mathbb{R}) \oplus H^2 ( \widehat{C}_\infty , \mathbb{R} ).
\end{align*}
\end{proposition}
\begin{proof}
This follows immediately from Lemmas \ref{lemma:local-global fibers}-\ref{lemma:isometry}-\ref{lemma:non-deg}.
\end{proof}

For $(t, \eta) \in B_\delta (\mathbb{C}) \times B_\rho ( \mathbb{C}^3 ) \setminus \Sigma$, the variety $\widehat{X}_{t,\eta}$ is a non-singular Kähler surface. Let $H^{p,q}(\widehat{X}_{t,\eta} ) \subset H^{p+q} (\widehat{X}_{t,\eta}, \mathbb{C} )$ denote the $(p,q)$ Hodge subspace.

\begin{corollary}\label{corollary:H^+}
For all $(t, \eta) \in B_\delta (\mathbb{C}) \times B_\rho ( \mathbb{C}^3 ) \setminus \Sigma$, the isomorphism in Proposition \ref{corollary:H^2} induces an isomorphism of the subspace 
\[
\big( H^{2,0}(\widehat{X}_{t,\eta}  ) \oplus H^{0,2}(\widehat{X}_{t,\eta} ) \big) \cap H^2 (\widehat{X}_{t,\eta}, \mathbb{R} ) 
\]
with a maximal positive-definite subspace of $\overline{H}^2 (M_{\varepsilon, t, \eta},\mathbb{R} )$.
\end{corollary}

\begin{remark}\label{remark:orientation}
In particular, from the complex orientation of $H^{2,0}(\widehat{X}_{t,\eta})$ we obtain a preferred orientation of a maximal positive-definite subspace of $\overline{H}^2 (M_{\varepsilon , t , \eta} , \mathbb{R} )$ by Corollary \ref{corollary:H^+} (using $H^{2,0} = \overline{H^{0,2}}$). We will use this orientation whenever we consider spin number of a weighted-homogeneous isolated hypersurface singularity in the case $b^+ (M_{\varepsilon , t , \eta} ) =2$ (see Definitions \ref{definition:spinnumber} and \ref{definition:spinf}).
\end{remark}

\begin{proof}
Let $\omega$ be a Kähler form on $\widehat{X}_{t,\eta}$ with the property that $\omega$ is exact on $M_{t,\eta} = \widehat{X}_{t,\eta} \setminus \hat{C}_\infty$. The space of complexified self-dual harmonic $2$-forms on the non-singular complex surface $\widehat{X}_{t,\eta}$ splits orthogonally as
\[
\mathcal{H}^+ (\widehat{X}_{t,\eta}) \otimes \mathbb{C} = H^{2,0}(\widehat{X}_{t,\eta}  ) \oplus H^{0,2}(\widehat{X}_{t,\eta} ) \oplus \mathbb{C} [\omega].
\]
This yields a corresponding orthogonal decomposition of the real self-dual harmonic $2$-forms
\[
\mathcal{H}^+ (\widehat{X}_{t,\eta}) = \Big( \big( H^{2,0}(\widehat{X}_{t,\eta}  ) \oplus H^{0,2}(\widehat{X}_{t,\eta} )\big) \cap \mathcal{H}^2(\widehat{X}_{t,\eta} ,\mathbb{R}) \Big) \oplus \mathbb{R} [\omega].
\]
Under the isomorphism from Proposition \ref{corollary:H^2}, the summand $\big( H^{2,0}(\widehat{X}_{t,\eta}  ) \oplus H^{0,2}(\widehat{X}_{t,\eta} )\big)\cap \mathcal{H}^2(\widehat{X}_{t,\eta} ,\mathbb{R}) \subset \mathcal{H}^+ (\widehat{X}_{t,\eta})$ is mapped into the summand $\overline{H}^2 (M_{\varepsilon ,t, \eta} , \mathbb{R}) \subset \overline{H}^2 (M_{\varepsilon ,t, \eta} , \mathbb{R})\oplus H^2 ( \widehat{C}_\infty )$ (since $\widehat{C}_\infty$ is a complex curve), and the summand $\mathbb{R}[\omega]\subset \mathcal{H}^+ (\widehat{X}_{t,\eta})$ is mapped into the summand $H^2 ( \widehat{C}_\infty , \mathbb{R}) \subset \overline{H}^2 (M_{\varepsilon ,t, \eta} , \mathbb{R})\oplus H^2 ( \widehat{C}_\infty )$ (since $\omega$ is exact on $M_{t,\eta}$).

Since the isomorphism in Proposition \ref{corollary:H^2} is an isometry for the canonical non-degenerate pairings, and $\mathcal{H}^+ (\widehat{X}_{t,\eta}) \subset  H^2 (\widehat{X}_{t,\eta}, \mathbb{R})$ is a maximal positive-definite subspace, the required result follows.
\end{proof}

\subsection{Differential forms on compactifications of Milnor fibers}

In light of Corollary \ref{corollary:H^+}, we now want to describe the space $H^{2,0}(\widehat{X}_{t,\eta}  )$ for $(t,\eta) \in B_\delta (\mathbb{C}) \times B_\rho ( \mathbb{C}^3 ) \setminus \Sigma$, which is just the space of holomorphic $2$-forms on $\widehat{X}_{t,\eta}$. When $t \neq 0$ and $\eta = 0$, Steenbrink \cite{steenbrink-intersection} using residue theory. For our later purposes, we also need to allow for $(t, \eta) \in \Sigma$ (in which case $\widehat{X}_{t,\eta}$ is singular), and then we will compute the global sections of the dualizing sheaf of $\widehat{X}_{t,\eta}$ by adapting the approach in \cite{steenbrink-intersection}. In what follows, we fix $(t,\eta) \in B_\delta (\mathbb{C}) \times B_\rho ( \mathbb{C}^3 )$ and denote $X := X_{t, \eta}$, $F: = F_{t,\eta} $, and $\widehat{X} := \widehat{X}_{t, \eta}$ for convenience.

We recall that if $V$ is a smooth variety of dimension $n$, then its \textit{dualizing sheaf} $\omega_V$ is the \textit{canonical sheaf}, whose sections are the algebraic $n$-forms. More generally, if $V$ is a possibly singular but still \textit{normal} variety (such as all considered in this section) its dualizing sheaf $V$ is given by $\omega_V = (j_V)_\ast \omega_{V_{reg}}$ where $j_V : V_{reg} \hookrightarrow V$ is the inclusion of the regular locus. 

\subsubsection{Sheaves of differential forms with poles}

We now introduce a sheaf of algebraic $3$-forms on $P$ with poles along $X$, which will play an important role. 

\begin{definition}
Let $U := P_{reg}\setminus X_{sing}$, and let $\omega_U (X\cap U)$ denote the sheaf of rational $3$-forms on $U$ with at worst a pole of order $1$ along the non-singular hypersurface $X \cap U $. Let $j: U \to P$ denote the inclusion. We define a sheaf of $\mathcal{O}_P$--modules on $P$ by $\omega_P (X) := j_\ast \omega_U (X \cap U)$. We call $\omega_P (X)$ the \textit{sheaf of $3$-forms on $P$ with at worst a pole order one along $X$}.
\end{definition}
For later purposes, we now describe the space of global sections $H^0 ( P, \omega_P (X))$.
Consider the 3-form on $\mathbb{C}^4 $ given by
\[
\Omega = \sum_{j=0}^3 (-1)^j w_j Z_j dZ_0 \wedge \ldots \wedge \widehat{dZ_j} \wedge \ldots \wedge dZ_{3},
\]
which has weight $1+w_1 + w_2 + w_3$ for the weighted $\mathbb{C}^\ast$ action on $\mathbb{C}^4$ with weights $(1, w_1 , w_2 , w_3 )$. Over $\mathbb{C}^4 \setminus 0$, the $3$-form $\Omega$ is \textit{non-vanishing}. It is also \textit{horizontal}, in the sense that it vanishes along the direction tangent to the $\mathbb{C}^\ast$ orbits. Indeed, this is the direction of the weighted Euler vector field $E=\sum_{j=0}^3w_jZ_j\partial/\partial_{Z_j}$, and $\Omega$ is obtained by contracting the standard volume form on $\mathbb C^4$ with $E$.

If $G$ is a polynomial in $Z_0 , \ldots , Z_1$ with degree $d-1 - w_1 - w_2 - w_3$ then, since $F$ has degree $d$, the differential $3$-form $G\Omega/F$ is invariant by the $\mathbb{C}^\ast$ action and horizontal; and thus it descends to a rational $3$-form on $U \subset P$, also denoted $G  \Omega / F$, with at worst a pole of order $1$ along $X\cap U $. We shall need the following calculations:

\begin{lemma}\label{lemma:sectionsP} We have
\begin{align*}
H^0 (P, \omega_P (X) )  &= \big\{ G \Omega / F \, \, | \, \, G \in \mathbb{C}[Z_0 , Z_1 , Z_2 , Z_3 ]_{d-1-w_1 -w_2 - w_3 } \big\} \, ,\\
& H^0 (P , \omega_P) = 0  \quad , \quad  H^1(P , \omega_P ) =0 .
\end{align*}
\end{lemma}

Before discussing the proof, recall that by $\mathcal{O}_P (n)$ we mean the sheaf of $\mathcal{O}_P$--modules associated to the graded $\mathbb{C}[Z_0 , Z_1 , Z_2 , Z_3]$--module $\mathbb{C}[Z_0 , Z_1 , Z_2 , Z_3] (n)$ (see \cite[\S 1.4.1]{dolgachev}). Concretely, we may think of a section of $\mathcal{O}_P(n)$ over a Zariski open $V \subset P$ as a rational function on $\mathbb{C}^4 \setminus 0$ of degree $n$ which is regular on the preimage of $V$ in $\mathbb{C}^4 \setminus 0$. By \cite[Theorem 1.4.1]{dolgachev}, we have
\begin{align}
H^0 ( P , \mathcal{O}(n) ) \cong \mathbb{C}[Z_0 , Z_1 , Z_2 , Z_3 ]_n \quad , \quad H^1 (P , \mathcal{O}(n) ) = 0 . \label{O(n)}
\end{align}

\begin{proof}[Proof of Lemma \ref{lemma:sectionsP}] Write $a=1+w_1+w_2+w_3$. By \cite[\S 2.1.5]{dolgachev}, we have an isomorphism $\mathcal{O}_P (-a) \cong \omega_P$. We recall how this can be obtained. Let $j : V \hookrightarrow P$ be inclusion of the locus $V$ where the weighted $\mathbb{C}^\ast$ action is free. (Equivalently, $V$ is the regular locus of $P$, $V = P_{reg}$.) Since $\Omega$ is a nowhere zero $3$-form on $\mathbb{C}^4 \setminus 0$ with weight $a$ and horizontal with respect to the $\mathbb{C}^\ast$ action, we obtain a natural isomorphism $\mathcal{O}_P (-a)|_V \to \omega_V$ by multiplication with $\Omega$. Since $P\setminus V$ has codimension $>1$ in $P$ then, by the Hartogs extension property for the reflexive sheaves $\mathcal{O}_P(-a)$ and $\omega_P$, we obtain an isomorphism
\[
\mathcal{O}_P (-a) \cong j_\ast \mathcal{O}_P (-a)|_V \xrightarrow{\cong} j_\ast \omega_V \cong \omega_P .
\]
From this and (\ref{O(n)}), the second line in Lemma \ref{lemma:sectionsP} follows.

We now describe an isomorphism $\mathcal{O}_P (d-a) \cong \omega_P (X)$. Over $U\subset V$, consider the morphism
\[
\mathcal O_P(d-a)|_{U} \longrightarrow\omega_{U}(X\cap U),\qquad G\longmapsto\frac{G}{F}\Omega.
\]
This is an isomorphism. Indeed, multiplication by $\Omega$ identifies homogeneous functions of degree $-a$ with regular $3$-forms on $U$, while $F$ is a local defining section for the smooth divisor $X\cap U$. 
Since $\mathcal O_P(d-a)$ is reflexive and $P\setminus U$ has codimension at least two, the Hartogs extension property gives
\[
\mathcal O_P(d-a) \cong j_*(\mathcal O_P(d-a)|_U) \cong j_*\omega_U(X\cap U) =\omega_P(X).
\]

Finally, by (\ref{O(n)}) we have $H^0(P,\mathcal O_P(d-a))
\cong\mathbb C[Z_0,Z_1,Z_2,Z_3]_{d-a}$, and under this identification a polynomial $G$ corresponds to the form $G\Omega/F \in H^0 (P , \omega_P (X) )$, which proves the first line in Lemma \ref{lemma:sectionsP}.
\end{proof}

\subsubsection{The residue short exact sequence}

We now relate $\omega_P (X)$ to the dualizing sheaf $\omega_X$ of $X$. Continue to denote $U = P_{reg}\setminus X_{sing}$, and let $\iota: X \hookrightarrow P$ denote the inclusion map. 

We have a morphism of sheaves of $\mathcal{O}_U$--modules
\[
Res_{X \cap U} : \omega_P (X)|_U \to  (\iota_\ast \omega_X )|_{U}
\]
which is obtained by taking the \textit{Poincaré residue} of $3$-forms on $U$ along the smooth divisor $X \cap U \subset U$. Concretely, if a $3$-form $\omega$ on $U$ has a pole of order at most one along $X \cap U$ then it can locally be expressed as $\omega = \alpha \wedge ds/s + \beta$ for a locally defining function $s$ for $X \cap U$ and local regular forms $\alpha$ and $\beta$; then the residue of $\omega$ along $X \cap U$ is given by $\alpha|_{X\cap U}$. We have a short exact sequence of sheaves of $\mathcal{O}_U$--modules:
\[
0 \to \omega_{U} \to (\omega_P (X))|_U  \xrightarrow{Res_{X\cap U}} (\iota_\ast \omega_X )|_{U} \to 0 .
\]


\begin{lemma} \label{lemma:residue}The map $Res_{U \cap X}$ uniquely extends to a morphism $Res_X$ of sheaves of $\mathcal{O}_P$--modules which fits in a short exact sequence of sheaves of $\mathcal{O}_P$--modules
\[
0 \to \omega_{P} \to \omega_P (X) \xrightarrow{Res_X} \iota_\ast \omega_X \to 0 .
\]
\end{lemma}

\begin{proof}
We first construct $Res_X$. We can write $Res_{X \cap U}$ as $Res_{X \cap U}:
\omega_U(X\cap U)\longrightarrow k_\ast \omega_{X\cap U}$, where $k:X\cap U\hookrightarrow U$ is the inclusion. It is not difficult to see that $X\setminus(X\cap U)$ is a finite set, and hence has codimension $2$ in $X$. The Hartogs extension property thus gives $j_*k_*\omega_{X\cap U}\cong\iota_\ast \omega_X$. Pushing forward $Res_{X\cap U}$ by $j$ therefore defines a morphism
\[
Res_X : = j_\ast ( Res_{X\cap U} ) :\omega_P(X)\longrightarrow
\iota_*\omega_X.
\]

Moreover, since $j_\ast$ is left exact, the short exact residue sequence over $U$ gives that
\[
0\longrightarrow\omega_P
\longrightarrow\omega_P(X)
\xrightarrow{Res_X }\iota_*\omega_X
\]
is exact. It remains to prove the surjectivity of $Res_X$.

We use the affine cone $C_X :=\{F=0\}\subset\mathbb C^4$. 
Let $V_i=\{Z_i\neq0\}\subset P$, and write $\widetilde V_i=\{Z_i\neq0\}\subset\mathbb C^4$ and $\widetilde X_i=C_X\cap\widetilde V_i$. We shall prove that every section of $\omega_X$ over $X\cap V_i$ is the residue of a section of $\omega_P(X)$ over $V_i$. Since $\widetilde V_i$ is an affine open cover of $P$, this will imply the surjectivity of $Res_X$. 

Let $\sigma\in H^0(X\cap V_i,\omega_X)$. On the smooth locus of $C_X$, consider the Poincare residue
\[
\Theta=
Res_{C_X}\left(\frac{\Omega}{F}\right).
\]
This is a nowhere-vanishing horizontal $2$-form. 
Let $\pi_X:C_X\setminus\{0\}\to X$ be the quotient map. Over $\pi_X^{-1}(X\cap U\cap V_i)$, the pullback $\pi_X^\ast \sigma$ is a regular horizontal $2$-form. Hence there is a unique regular function $h$ such that $\pi_X^*\sigma=h\Theta$. Since $\pi_X^\ast \sigma$ is invariant under the $\mathbb C^*$-action, whereas $\Theta$ has weight $a-d$, the function $h$ is homogeneous of weight $d-a$, where $a=1+w_1+w_2+w_3$. 

The complement of $\pi_X^{-1}(X\cap U\cap V_i)$ in
$\widetilde X_i$ has codimension at least two, because $X\setminus(X\cap U)$ is finite. The Hartogs extension property implies 
that $h$ extends uniquely to a regular function on $\widetilde X_i$. 
Since $\widetilde X_i$ is the hypersurface defined by $F$ in the affine variety
$\widetilde V_i$, the function $h$ lifts to a regular function $H$ on $\widetilde V_i$. Moreover, since $F$ is weighted homogeneous, we may choose $H$ homogeneous of weight $d-a$.

As in the proof of Lemma \ref{lemma:sectionsP}, the differential form $\alpha=H\Omega / F$ defines a section of $\omega_P(X)$ over $V_i$. On $X\cap U\cap V_i$, its residue satisfies
\[
\pi_X^*\bigl(Res(\alpha)\bigr)
=
(H|_{C_X})\Theta
=h\Theta
=\pi_X^*\sigma.
\]
Thus $Res(\alpha)=\sigma$ on
$X\cap U\cap V_i$, and hence on all of
$X\cap V_i$. This proves that the residue
map is surjective over every $V_i$, and
completes the proof.
\end{proof}

\subsubsection{Differential forms on $\widehat{X}$}

Finally, we describe the global sections of $\omega_X$ and $\omega_{\widehat{X}}$. For $\alpha \in \mathbb{Z}_{\geq 0}^3$ such that $\sum_{j=1}^3 (1+\alpha_j ) w_j \leq  d-1 $, consider the monomials of degree $d-1-w_1 -w_2 - w_3$ given by
\[
Z^\alpha := Z_{0}^{d-1-\sum_{j=1}^3 (1+\alpha_j ) w_j } Z_1^{\alpha_1} Z_2^{\alpha_2}Z_3^{\alpha_3} .
\]
Define 3-forms on $P$ with poles along $X$ by 
\[
\Omega_\alpha := Z^\alpha \Omega / F \in H^0 ( P , \omega_P (X) ).
\]

\begin{proposition}\label{proposition:formsX}
The forms $\omega_\alpha := Res_X (\Omega_\alpha )$, ranging over $\alpha \in \mathbb{Z}_{\geq 0}^3$ such that $\sum_{j=1}^3 (1+\alpha_j ) w_j \leq  d-1 $, give a basis of the complex vector space $H^0 (X, \omega_X )$.  
\end{proposition}
\begin{proof}
The long exact sequence in cohomology of the residue sequence in Lemma \ref{lemma:residue}, combined with Lemma \ref{lemma:sectionsP}, yields an exact sequence
\[
0 = H^0 (P, \omega_P) \to H^0 ( P , \omega_P (X) ) \to H^0 (X, \omega_X ) \to H^1 (P, \omega_P ) = 0.
\]
Hence $H^0 ( P , \omega_P (X) ) \cong H^0 (X, \omega_X )$ via the residue map $Res_X$. By Lemma \ref{lemma:sectionsP} the forms $\Omega_\alpha$, over the stated range of $\alpha$'s, give a basis of $H^0 ( P , \omega_P (X) )$. Hence the required result now follows.
\end{proof}

Let $p : \widehat{X} \to X$ denote the blowdown map, corresponding to the resolution of the cylic quotient singularities at infinity in $X$. Since $p : p^{-1} ( X_{reg} ) \to X_{reg}$ is an isomorphism, we have a natural morphism of sheaves $p_\ast \omega_{\widehat{X}} \to \omega_X$ of $\mathcal{O}_X$--modules. Since cylic quotient surface singularities are \textit{rational}, its follows that $p_\ast \omega_{\widehat{X}} \to \omega_X$ is an \textit{isomorphism}. From Proposition \ref{proposition:formsX} we immediately obtain:


\begin{proposition}\label{proposition:formsXhat}
The forms $\omega_\alpha \in H^0 (X, \omega_X )$, ranging over $\alpha \in \mathbb{Z}_{\geq 0}^3$ such that $\sum_{j=1}^3 (1+\alpha_j ) w_j \leq  d-1 $, uniquely lift to forms $\widehat{\omega}_\alpha \in H^0 ( \widehat{X}, \omega_{\widehat{X}} )$ which give a basis of $H^0 ( \widehat{X}, \omega_{\widehat{X}} )$. 

In particular, when $\widehat{X}$ is a non-singular surface the forms $\widehat{\omega}_\alpha$ give a basis of the space $H^{2,0}(\widehat{X}) \cong H^0 ( \widehat{X}, \omega_{\widehat{X}} )$.
\end{proposition}

It is convenient at this point to give a more explicit formula for these forms. Recall that $X = X_{t, \eta}$, $\widehat{X} = \widehat{X}_{t, \eta}$, etc, where $(t, \eta) \in B_\delta ( \mathbb{C} ) \times B_\rho ( \mathbb{C}^3 )$. Thus, denote by $\omega_{\alpha} (t, \eta )$ and $\widehat{\omega}_\alpha (t, \eta)$ the forms on $X_{t, \eta}$ and $\widehat{X}_{t, \eta}$ corresponding to $\omega_\alpha$ and $\widehat{\omega}_{\alpha}$, respectively, and similarly for $\Omega_\alpha (t, \eta) \in H^0 (P, \omega_P ( X_{t, \eta} )$. Consider the affine locus $M_{t, \eta} := X_{t,\eta} \cap \{ Z_0 \neq 0 \} \subset \mathbb{C}^3$, cut out by the equation $f_\eta (x_1 , x_2 , x_3 ) -t = 0$. Introduce the notation $x^\alpha := x_1^{\alpha_1}x_{2}^{\alpha_2}x_3^{\alpha_3}$. We then have
\[
\Omega_{\alpha}(t, \eta) |_{\mathbb{C}^3} =  \frac{x^\alpha dx_1 \wedge dx_2 \wedge dx_3 }{f_\eta - t }.
\]
Thus, on the regular locus of $M_{t, \eta}$ we have the following description of the forms $\omega_\alpha, \widehat{\omega}_\alpha$ in terms of ordinary Poincaré residues:
\begin{align}
\omega_{\alpha}(t, \eta) |_{(M_{t,\eta})_{reg}} = \widehat{\omega}_\alpha (t, \eta)|_{(M_{t, \eta})_{reg}} = Res_{f_\eta = t } \frac{x^\alpha dx_1 \wedge dx_2 \wedge dx_3 }{f_\eta - t }.\label{omega}
\end{align}

\section{The spin number of the singularity and the spectrum}\label{section:weights}

In this section we prove Theorem \ref{theorem:spin_weights}. Throughout, we work in the same setup as \S \ref{section:AG}. 

\subsection{Maximal positive-definite frames from differential forms} \label{subsubsection:strategy}

We begin describing a family of maximal positive-definite frames that we crucially study to obtain Theorem \ref{theorem:spin_weights}. 

By Proposition \ref{proposition:formsXhat} we have a basis of algebraic $2$-forms $\widehat{\omega}_\alpha (t,\eta) \in H^0 (\widehat{X}_{t,\eta},\omega_{\widehat{X}_{t,\eta}})$ on each fiber of the family from (\ref{deformation-global2}), 
\[
\widehat{X}_{t,\eta} \to \widehat{\mathcal{X}}\xrightarrow{\widehat{\pi}} B_\delta (\mathbb{C}) \times B_\rho (\mathbb{C}^3 ) \ni (t, \eta ).
\]
The above family defines a locally trivial smooth fiber bundle on the complement of the discriminant locus $\Sigma$. By Lemma \ref{lemma:discriminant}, the discriminant locus agrees with the discriminant locus $\Sigma$ of the local deformation (\ref{deformation}). Thus $\Sigma$ is disjoint from the family of loops 
\begin{align}
(\partial B_\delta (\mathbb{C} ))\times \{ \eta \} \label{eta-loop}
\end{align}
in $B_\delta (\mathbb{C} ) \times B_\rho (\mathbb{C}^3 )$ parametrised by $\eta \in B_\rho ( \mathbb{C}^3 )$. 

Fix a basepoint $t_0 \in \partial B_\delta ( \mathbb{C})$ once and for all. Recall that $d>0$ stands for $d = \mathrm{deg}(f)$. We consider the monodromy diffeomorphisms 
\[
\widehat{h}_{\eta, s} : \widehat{X}_{t_0 , \eta} \to \widehat{X}_{t_0 e^{2\pi is , \eta}}
\]
associated to the path $s \in [0,d] \mapsto (e^{2 \pi i s}t_0 , \eta )$ travelling $d$ times the loop (\ref{eta-loop}). In the case $\eta = 0$, there is a concrete formula for the monodromy (\cite[\S 9]{milnor}): on the affine part it is given by
\[
\widehat{h}_{\eta=0 , s} (x_1 , x_2 , x_3 ) = (e^{2\pi i(w_1/d ) s}x_1 , e^{2\pi i(w_2/d ) s}x_2 , e^{2\pi i(w_3/d ) s}x_3 ).
\]

For each $\eta \in B_\rho ( \mathbb{C}^3 )$, we consider the path of deRham cohomology classes on $\widehat{X}_{t_0 ,\eta}$  given by
\begin{align}
      \widehat{h}_{ \eta , s}^\ast [\widehat{\omega}_\alpha (t_0 ,\eta)]\in H^2 (\widehat{X}_{t_0 ,\eta},\mathbb{C}) \quad (s \in [0,d]).\label{pathsofforms}
\end{align}

Since $\widehat{h}_{\eta=0,s=d} = \mathrm{Id}$ then the path (\ref{pathsofforms}) forms a \textit{loop} as $s$ varies in $[0,d]$. Hence, by Corollary \ref{corollary:H^+}, taking real and imaginary parts in (\ref{pathsofforms}) and restricting those forms to the Milnor fiber $M_{\varepsilon , t , \eta} \subset \widehat{X}_{  t, \eta}$ gives a loop $e_\eta (s)$ ($s \in [0,d]$) of maximal positive-definite frames in $\overline{H}^2 (M_{\varepsilon , t_0 ,\eta},\mathbb{R})$, and thus a homotopy class $[ e_\eta ] \in \pi_1 \mathcal{E}(\overline{H}^2 (M_{\varepsilon , t_0 ,\eta}, \mathbb{R} ))$. The monodromy of the family (\ref{deformation-global2}) over the contractible locus $\{ t_0 \} \times B_\rho (\mathbb{C}^3)$ gives a homotopically canonical identification of the manifolds $\widehat{X}_{t_0 , \eta}$ for different values of $\eta \in B_\rho ( \mathbb{C}^3)$. Under this identification, we clearly have that $[e_\eta ]$ is independent of the choice of 
$\eta \in B_\rho ( \mathbb{C}^3 )$. 

In what follows we first analyse the homotopy class $[e_\eta]$ for a generic value of $\eta\in B_\rho ( \mathbb{C}^3)$, and show that it agrees with the spin number of $f$. We then analyse the homotopy class $[e_{\eta=0}]$ and obtain an explicit formula for it in terms of the weights of $f$. From this, Theorem \ref{theorem:spin_weights} will follow.

\subsection{Morsification and the spin number}

We now fix a value of $\eta \in \mathbb{C}^3$ in $0 < |\eta|\leq \rho$ which is \textit{generic}, so that all critical points of $f_\eta$ in $B_\varepsilon (\mathbb{C})$ are non-degenerate and have distinct critical values. Hence, by Lemma \ref{lemma:localisationcrit}, all the critical values of $f_\eta$ are non-degenerate and have distinct critical values. For such $\eta$, we have:
\begin{proposition}\label{proposition:Delta(eta)}
The homotopy class $[e_\eta] \in  \pi_1 (\mathcal{E}(\overline{H}^2(M_{\varepsilon, t_0 , \eta}, \mathbb{R}))$ (see Corollary \ref{corollary:H^2}) agrees with the spin number $\Delta (f)$.
\end{proposition}
\begin{proof}
Consider the holomorphic Lefschetz fibration with compact fibers 
\begin{align}
\widehat{f}_\eta : \widehat{\mathcal{X}}_\eta \to B_\delta ( \mathbb{C})\label{LF}
\end{align}
obtained by restriction of (\ref{deformation-global2}) to $B_\delta (\mathbb{C} ) \times \{\eta\}$: thus, the fiber of (\ref{LF}) over $t \in B_\delta (\mathbb{C})$ is the compact complex surface $\widehat{X}_{t,\eta}$. Then $\widehat{f}_\eta$ has $\mu$ critical values $t_1 , \ldots , t_\mu \in \mathrm{int} B_\delta (\mathbb{C} )$, whose fibers contain a unique critical point (that is furthermore non-degenerate).
For (\ref{LF}), choose a distinguished basis of vanishing paths $\gamma_1, \ldots , \gamma_\mu$ in $B_\delta ( \mathbb{C} )$, where $\gamma_i$ goes from the basepoint $t_0 \in \partial B_\delta (\mathbb{C})$ to $t_i$. Let $\ell_1, \ldots , \ell_\mu $ be the corresponding collection of loops in $B_\delta ( \mathbb{C} ) \setminus \{ t_1 , \ldots , t_\mu \}$ based at $t_0$, with $\ell_i$ traveling once around $t_i$ along $\gamma_i$. Let $S_1 , \ldots , S_\mu$ be the distinguished basis of vanishing spheres in corresponding to $\gamma_1 , \ldots , \gamma_\mu$. By Lemma \ref{lemma:discriminant}, the vanishing spheres can be taken to be contained in the local Milnor fiber $M_{\varepsilon, t_0 , \eta} \subset \widehat{X}_{t_0 , \eta}$.

Let $\widehat{h}_{i,s} : \widehat{X}_{t_0 , \eta} \to \widehat{X}_{t_0 e^{2\pi i s} , \eta }$ denote the monodromy diffeomorphism of (\ref{LF}) along $\ell_i (s)$, $0 \leq s \leq 1$. By Lemma \ref{lemma:discriminant}, the diffeomorphism $\widehat{h}_{i,s=1}$ is supported in the local Milnor fiber $M_{\varepsilon,t_0 , \eta}$ and there it is given by the Dehn twist $\tau_{S_i}$ on the vanishing sphere $S_i$.

Since the counterclockwise loop $\partial B_\delta ( \mathbb{C})$ is homotopic to $\ell_1 \circ \ldots \circ \ell_\mu$ (composed from right to left) in $B_\delta ( \mathbb{C} ) \setminus \{ t_1 , \ldots , t_\mu\}$ relative to $t_0$, we readily obtain the following:
\begin{lemma}\label{lemma:paths}
The homotopy class $[e_\eta] \in  \pi_1 (\mathcal{E}(\overline{H}^2(M_{\varepsilon, t_0 , \eta}, \mathbb{R}))$ equals the class of the loop of frames obtained from the following composition of $d\cdot\mu$ paths of maximal positive-definite frames in $\overline{H}^2(M_{\varepsilon,t_0 , \eta} , \mathbb{R} )$:
\begin{itemize}
\item The path from the frame $[\widehat{\omega}_\alpha( t_0 , \eta )]$ to the frame $\tau_{S_1}^\ast [\widehat{\omega}_\alpha( t_0 , \eta )]$ given by \[
\widehat{h}_{1,s}^\ast [\widehat{\omega}_\alpha (  \ell_1 (s) , \eta )] \quad (0 \leq s \leq 1).
\]
\item The path from the frame $\tau_{S_1}^\ast [\widehat{\omega}_\alpha ( t_0 , \eta)]$ to the frame $\tau_{S_2}^\ast \tau_{S_1}^\ast [\widehat{\omega}_\alpha ( t_0 , \eta )]$ given by 
\[\widehat{h}_{2,s}^\ast \tau_{S_1}^\ast [\widehat{\omega}_\alpha( \ell_2 (s) , \eta )] \quad (0 \leq s\leq 1).\]
\item $\cdots$
\item The path from the frame $\tau_{S_{\mu -1}}^\ast \cdots \tau_{S_1}^\ast (\tau_{S_\mu}^\ast \cdots \tau_{S_1}^\ast )^{d-1} [\widehat{\omega}_\alpha ( t_0 , \eta )]$ to the frame $[\widehat{\omega}_\alpha ( t_0 , \eta )]$ given by \[
\widehat{h}_{\mu,s}^\ast \tau_{S_{\mu -1}}^\ast \cdots \tau_{S_1}^\ast (\tau_{S_\mu}^\ast \cdots \tau_{S_1}^\ast )^{d-1} [\widehat{\omega}_\alpha ( \ell_\mu (s) , \eta)] \quad(0 \leq s \leq 1)
\].
\end{itemize}
\end{lemma}

On the other hand, by the definition of the spin number $\Delta (f)$ (cf. Definition \ref{definition:spinnumber} and Definition \ref{definition:spinf}), once we choose the initial frame $[\widehat{\omega}_\alpha (  t_0 , \eta )]$ the spin number is also obtained by the concatenation of $d\cdot \mu$ paths with identical endpoints as those above. It remains to check that the $d\cdot \mu$ paths from Lemma \ref{lemma:paths} are homotopic to those appearing in the definition of the spin number (relative to their endpoints).

To see this, we use the well-known simultaneous resolution of surface double points (non-degenerate critical points) \cite{atiyah}, as we now discuss. For each $i = 1, \ldots , \mu$ let $D_i \subset \mathbb{C}$ be a very small disk around $t_i$; let $\widehat{\mathcal{X}}_i :=\widehat{f}_\eta^{-1} (D_i ) $ and $\widehat{f}_i := \widehat{f}_\eta :\widehat{\mathcal{X}}_i \to D_i$; let $\rho_i  : D \to D_i$ be the branched double cover from a disk $D \subset \mathbb{C}$ centered at $0$ given by $\rho_i (z)= (t_i + z)^2$; and let $\widetilde{\mathcal{X}}_i$ denote the fiber product of $ \widehat{f}_\eta :\widehat{\mathcal{X}}_i \to D_i$ with $\rho_i : D \to D_i$. Then $\widetilde{\mathcal{X}}_i$ is a complex $3$-fold with an ordinary double point, and with a canonical map to $D$ which we denote $\widetilde{f}_i$. By \cite{atiyah}, there is a \textit{simultaneous resolution} 
\[
\begin{tikzcd}
\mathcal{W}_i \arrow{rr}{p_i} \arrow{dr}{g_i } &  &  \widetilde{\mathcal{X}}_i    \arrow{dl}{\widetilde{f}_i} \\
& D  & 
\end{tikzcd},
\]
which means that
\begin{enumerate}
\item $p_i$ is a resolution of singularities,
\item $ g_i^{-1} (z ) \xrightarrow{p_i} \widetilde{f}_i^{-1} (z)= \widehat{X}_{t=z^2,\eta} $ is an isomorphism when $z \neq 0$ and a minimal resolution of singularities when $z = 0$.
\end{enumerate}
In particular, we now have that \textit{all} fibers $W_{z,i} := g_i^{-1}(z)$ ($z \in D$) of $g_i : \mathcal{W}_i \to D$ are non-singular, and hence $g_i$ defines a smooth fiber bundle. Since the base $D$ is contractible, $g_i$ induces a canonical identification of the cohomology of its fibers $W_{z,i}$. In what follows, we will typically abuse notation by identifying $W_{z,i}$ with $\widehat{X}_{t=\rho_i (z), \eta}$ for $z \neq 0$ via the isomorphism $g_i$. 

Now, for $z \in D\setminus 0$ the holomorphic $2$-forms $\widehat{\omega}_\alpha (t=\rho_i (z),\eta )$ on $\widehat{X}_{t = \rho_i (z) , \eta}$ can be regarded as holomorphic $2$-forms on $W_{z,i} = \widehat{X}_{t = \rho_i (z) , \eta}$, and in this case we denote these forms by $\omega_{\alpha,i}(z)$. By construction, the forms $\omega_{\alpha,i}(z)$ over all $\alpha$ give a basis of the holomorphic $2$-forms on $W_{z,i}$ ($z\neq 0$). 

 \begin{lemma}\label{lemma:simres}
The holomorphic $2$-forms $\omega_{\alpha , i}(z)$ on $W_{z,i}$ ($z \in D\setminus 0$) admit a holomorphic extension to a basis of holomorphic $2$-form $\omega_{\alpha , i }(z=0)$ on $W_{z=0 ,i}$.
\end{lemma}
\begin{proof}
The map $W_{z,i} \to \widehat{X}_{t=z^2, \eta}$ induces a map on global sections of the dualizing sheaves
\begin{align}
\phi_z : H^0 (W_{z,i} , \omega_{W_{z,i}}) \to H^0 (\widehat{X}_{t=z^2, \eta} , \omega_{\widehat{X}_{t=z^2, \eta}} ) \quad (z \in D).\label{map-sections}
\end{align}
Since $W_{z,i} \to \widehat{X}_{t=z^2, \eta}$ is an isomorphism when $z \neq 0$ then (\ref{map-sections}) is an isomorphism in that case. When $z=0$ the map $W_{z=0,i} \to \widehat{X}_{t=0, \eta}$ is the minimal resolution of the ordinary double point. Since ordinary double points of surfaces are \textit{rational} singularities, it follows that (\ref{map-sections}) is an isomorphism when $z=0$ as well.

Now, we have constructed for each $(t,\eta) \in B_\delta (\mathbb{C}) \times B_\rho (\mathbb{C}^3)$ a basis $\widehat{\omega}_\alpha (t, \eta)$ of the global sections of the dualizing sheaf of $\widehat{X}_{t,\eta}$.
The sections $\phi_{z}^{-1} ( \widehat{\omega}_{\alpha} (t=z^2 , \eta ) )$ agree with $\omega_{\alpha,i}(z)$ over $z \neq 0$ and over $z=0$ provide a holomorphic extension to a basis, as required.
\end{proof}

We can use Lemma \ref{lemma:simres} to establish the homotopy (relatiev to endpoints) between the paths in Lemma \ref{lemma:paths} and those in the definition of the spin number of $f$. We show this for the first path in Lemma \ref{lemma:paths}, for simplicity (the rest are identical). Let $\pi_{S_1} : \overline{H}^2 (M_{\varepsilon , t_0 , \eta},\mathbb{R}) \to \overline{H}^2 (M_{t_0 , \eta},\mathbb{R} )$ denote the projection to the orthogonal complement of the homology class $[S_1]$ of the vanishing sphere. By Lemma \ref{lemma:detection}, it suffices to show the following

\begin{lemma}
The loop of maximal positive-definite frames in $\overline{H}^2 (M_{\varepsilon , t_0 , \eta},\mathbb{R})$ given by
\begin{align}
\pi_{S_1} ( \widehat{h}_{i=1,s}^\ast [\widehat{\omega}_\alpha ( \ell_1 (s) , \eta )]) \quad (0 \leq s \leq 1)\label{loopr1}
\end{align}
is null-homotopic as a free loop.
\end{lemma}
\begin{proof}
To show this, we suppose again for simplicity that $t_0 =1$, $t_1 = 0$, $D $ is the unit disk around $0$, and then $\rho_1 (z) = z^2$. For $r \in (0,1]$, let 
\[
\widehat{h}_{s,r} : \widehat{f}_{i=1}^{-1} (r) = \widehat{X}_{r, \eta} \to \widehat{f}_{i=1}^{-1}(re^{2\pi is} ) = \widehat{X}_{re^{2\pi is} , \eta} \]
denote the monodromy diffeomorphism of the family $\widehat{f}_1 $ associated to the path $t = re^{\pi i s}$ ($0 \leq s \leq 1$) in $D_1$. For each $r \in [0,1]$, let 
\[
h_{s, r} : W_{\sqrt{r} , i=1} \to W_{\sqrt{r} e^{\pi is} , i=1}
\]
denote the monodromy diffeomorphism of $g_1$ associated to the loop $z= \sqrt{r} e^{\pi i s}$ ($0\leq s \leq 1$) in $D$. When $r =0$, $h_{s,r=0}$ is just the identity map for all $s$, and for $r \in (0,1]$ we have $\widehat{h}_{s,r} = h_{s,r}$ and $\omega_{\alpha ,1}(z=\sqrt{r} e^{\pi is}) = \widehat{\omega}_\alpha ( t=r e^{2\pi is} , \eta )$. 

Consider the following family parametrised by $r\in (0,1]$ of loops of $2$-forms 
\begin{align}
\pi_{S_1} h_{s,r}^\ast \omega_{\alpha, 1} (z=\sqrt{r} e^{\pi is} ) \quad (0 \leq s \leq 1).\label{def-simres}
\end{align}
At $r =1$ (\ref{def-simres}) gives the loop (\ref{loopr1}). By Lemma \ref{lemma:simres}, (\ref{def-simres}) extends over $r = 0$ (\ref{def-simres}) as the constant loop based at the form $\omega_{\alpha, 1} (z=0) $ on $W_{z=0,i=1}$, and as $\alpha$ varies those give a basis for the holomorphic $2$-forms on $W_{z=0,i=1}$. It follows that as $r \in [0,1]$ the family (\ref{def-simres}) gives, after passing to deRham cohomology and taking real and imaginary parts, a homotopy of loops of maximal positive-definite frames in $\overline{H}^2 ( M_{\varepsilon , t_0 , \eta},\mathbb{R})$ from (\ref{loopr1}) to a constant loop, as desired.
\end{proof}

With this, the proof of Proposition \ref{proposition:Delta(eta)} is complete.
\end{proof}

\subsection{The case $\eta=0$}\label{subsection:total}

Finally, we give a formula for the homotopy class $[ e_{\eta=0} ]$ in terms of the weights of the singularity $f$. In what follows let $\widehat{h}_s := \widehat{h}_{\eta=0 , s} : \widehat{X}_{t_0 , \eta=0} \to \widehat{X}_{t_0 e^{2\pi i s} , \eta=0}$ denote the monodromy diffeomorphism defined earlier. The next result says that the holomorphic $2$-form $\widehat{\omega}_{\alpha}(t,\eta=0)$ undergoes complex rotations under the monodromy diffeomorphisms $\widehat{h}_s$.

\begin{lemma}\label{lemma:rotation}
We have the following identity of $2$-forms on $\widehat{X}_{t_0 , \eta=0}
$, for all $s \in \mathbb{R}$:
\[
\widehat{h}_{s}^\ast \widehat{\omega}_\alpha ( t = t_0 e^{2\pi i s} , \eta=0 ) = \mathrm{exp}\Big\{ \frac{2\pi is}{d} \cdot \big( \sum_{j=1}^3 w_j (\alpha_j +1) - d \big) \Big\} \cdot \widehat{\omega}_\alpha (t =t_0  , \eta=0). \]
\end{lemma}
\begin{proof}
Using $f(\widehat{h}_s (x_1 , x_2 , x_3 ) ) = e^{2\pi i s}f(x_1 , x_2 , x_3)$ and the formula (\ref{omega}) for the $2$-form $\widehat{\omega}_\alpha (t, \eta)$ on the affine piece of $\widehat{X}_{t, \eta}$, we compute the pullback form $\widehat{h}_{s}^\ast \widehat{\omega}_\alpha ( t = t_0 e^{2\pi i s} , \eta=0 )$ on the affine piece of $\widehat{X}_{t_0, \eta=0}$ as follows:
\begin{align*}
\widehat{h}_{s}^\ast \widehat{\omega}_\alpha ( t = t_0 e^{2\pi i s} , \eta=0 ) &= \mathrm{Res}_{f=t_0} \frac{\big( \prod_{j =1}^3 (e^{2\pi i (w_j/d) s})^{\alpha_j +1} \big)\cdot x_{1}^{\alpha_1}x_{2}^{\alpha_2}x_{3}^{\alpha_3} dx_1 \wedge dx_2 \wedge dx_3 }{e^{2\pi i s} (f - t_0 )}\\
& = \mathrm{exp}\Big\{ \frac{2\pi is}{d} \cdot \big( \sum_{j=1}^3 w_j (\alpha_j +1) - d \big) \Big\} \cdot \widehat{\omega}_\alpha (t =t_0 , \eta=0 ).
\end{align*}
From this, the required formula follows.
\end{proof}

\begin{corollary}\label{corollary:totalrotation}
The homotopy class 
\[
[e_{\eta=0}] \in\pi_1 \mathcal{E}( \overline{H}^2(M_{\varepsilon, t_0 , \eta=0}  , \mathbb{R} )) \cong \begin{cases}
0 &  \text{if} \quad b^+ (M_{\varepsilon, t_0 , \eta=0} ) < 2\\
\mathbb{Z} & \text{if} \quad b^+ (M_{\varepsilon, t_0 , \eta=0}) =2\\
\mathbb{Z}/2 & \text{if} \quad b^+ (M_{\varepsilon, t_0 , \eta=0}) >2
\end{cases},
\]
corresponds to 
\[
- \sum_{\substack{k \in \mathbb{Z}^{3}_{>0} \, \, \mathrm{ such}\, \mathrm{that}\\
d - \sum_{j=1}^3 k_j w_j >0}} \big( d - \sum_{j=1}^3 k_j w_j  \big).
\]
(Here, in the case $b^+ (M_{\varepsilon, t_0 , \eta=0}) =2$ we use the orientation of a maximal positive-definite subspace described in Remark \ref{remark:orientation} to define the spin number in $\mathbb{Z}$).
\end{corollary}

\begin{proof}
By Lemma \ref{lemma:rotation} each loop of vectors $\widehat{h}_s^\ast [\widehat{\omega}_\alpha (t = t_0 e^{2\pi i s} , \eta=0) ]$, $0 \leq s \leq d$, undergoes $- (d - \sum_{j=1}^3 w_j (\alpha_j +1 ) )$ complex rotations. Write $(k_1 , k_2 , k_3 ) = (\alpha_1 +1, \alpha_2 +1 , \alpha_3 +1 )$, so the conditions $\alpha  \in \mathbb{Z}_{\geq 0}^3$ and $\sum_{i=1}^3 w_i (\alpha_i +1) \leq d-1$ now read
\[
k \in \mathbb{Z}_{>0}^3 \quad \text{and} \quad  d - \sum_{j=1}^3 k_j w_j >0 .
\]
Thus, summing the number of complex rotations over all possible $k$ yields the stated value corresponding to $[e_{\eta=0}]$.
\end{proof}

\begin{proof}[Proof of Theorem \ref{theorem:spin_weights}] Follows from By Proposition \ref{proposition:Delta(eta)} and Corollary \ref{corollary:totalrotation}, and by what was said in \S \ref{subsubsection:strategy}, it follows that the spin number of the vanishing spheres $S_1, \ldots , S_\mu $ (repeated $d$ times) in $\widehat{X}_{t, \eta}$ ($(t,\eta)\notin \Sigma$) is given by the formula in \ref{corollary:totalrotation}. Since the Milnor fiber complement $\widehat{X}_{t,\eta} \setminus M_{\varepsilon , t, \eta}$ is non-degenerate (Definition \ref{definition:non-degenerate}, Lemma \ref{lemma:non-deg}), by Lemma \ref{lemma:isometry} the spin number of the vanishing spheres in $\widehat{X}_{t,\eta}$ coincides with the spin number of the same spheres in the Milnor fiber $M_{\varepsilon , t , \eta}$.
\end{proof}




\section{Examples and applications}\label{section:examples}

We conclude discussing some applications of Theorem \ref{thm:KLMME} and the formula for the spin number in Theorem \ref{theorem:spin_weights} to the construction of exotic diffeomorphisms of closed complex surfaces and symplectic $4$-manifolds. For previously known examples see \cite{baraglia-konno-irreducible,KLMME3,konno2026}.

\subsection{Embeddings of Milnor fibers in surfaces of general type}

We first discuss an general example leading to the proof of Corollary \ref{corollary:embedding1}.

For a given isolated hypersurface singularity $f$, it is fairly straightforward to construct a high degree non-singular hypersurface $X \subset \mathbb{C}P^3$ such that the local Milnor fiber of $f$ smoothly embeds in $X$. The canonical spin-c structure on $X$ is the one with $c_1 (\mathfrak{s}) = - c_1 (K_X)$, where $K_X$ is the canonical bundle on $X$, and this has $SW(X,\mathfrak{s}) = \pm 1$ (\cite{morgan}). However, no $X \subset \mathbb{C}P^3$ satisfies the divisibility properties from Theorem \ref{thm:KLMME}. However, we can modify the construction by replacing $\mathbb{C}P^3$ with a weighted projective space and constructing an embedding of the Milnor fiber of $f$ into a non-singular hypersurface in weighted projective space. (Again, see \cite{dolgachev,fletcher} for background on weighted projective spaces.)

\begin{proposition}\label{proposition:embedding}
For any isolated hypersurface singularity $f : (\mathbb{C}^3,0) \to (\mathbb{C},0)$ there exists infinitely-many homeomorphism classes of canonically polarized\footnote{A compact complex surface $X$ is \textit{canonically polarized} if its canonical bundle $K_X$ is ample.} complex surfaces $X$ such that:
\begin{enumerate}
\item the local Milnor fiber $M(f)$ of $f$ has a smooth embedding into $X$, and
\item $X$ satisfies the assumptions of Theorem \ref{thm:KLMME} for the canonical spin-c structure on $X$ (characterised by $c_1 (\mathfrak{s}) = -c_1(K_X )$, where $K_X$ is the canonical bundle of $X$) and for the vanishing spheres resulting from the embedding from (1).
\end{enumerate}
\end{proposition}

\begin{proof}
Consider the weighted complex projective space $\mathbb{P}(1,n,1,1)$, with homogeneous coordinates $x_0 , x_1 , x_2 , x_3$, and for an integer $n>1$ to be specified later. This variety has a unique singular point at $0:1:0:0$. We shall now construct an embedding of a local Milnor fiber of $f$ in a smooth hypersurface of $\mathbb{P}(1,n,1,1)$.

First, by the \textit{finite determinacy Theorem} the function germ $f: ( \mathbb{C}^3 , 0 ) \to (\mathbb{C},0)$ is uniquely determined by its $k$-jet $J^k (f)$ (up to a local analytic change of coordinates near $(0,0,0)\in\mathbb{C}^3$) for some $k>0$. In particular, we may assume that $f$ is a polynomial in $x_1 , x_2 , x_3$. Then every monomial $x_1^{\alpha_1}x_2^{\alpha_2}x_3^{\alpha_3}$ of $J^k (f)$ has (weighted) degree $\leq nk $, so if $d $ is an integer with $nk \leq d$ then the $k$-jet $J^k (f)$ can be homogenized in $x_0$ to obtain a weighted-homogeneous polynomial $\widehat{f}$ in $x_0 , x_1 , x_2 , x_3$ of degree $d$.

Consider the family of hypersurfaces in weighted projective space $\mathbb{P}(1,n,1,1)$ given by
\[
X_{t,P} := \{ P + \widehat{f} - tx_0^d =0 \} \subset \mathbb{P}(1,n,1,1),
\]
and parametrised by $t \in \mathbb{C}$ and a weighted-homogeneous polynomial $P = P(x_0 , x_1 , x_2 , x_3 )$ of degree $d$ whose $k$-jet at $(1,0,0,0)$ vanishes. Taking $d = mn$ for some integer $m >k$ , we can view $P$ as a section of $\mathcal{O}_{\mathbb{P}(1,n,1,1)}(n)^{\otimes m}$. Now, $\mathcal{O}_{\mathbb{P}(1,n,1,1)}(n)$ is an ample line bundle so Bertini's Theorem gives us for $m \gg0$ and a ``generic'' choice of $P$ that the hypersurface $X_{t=0, P}$ is non-singular except possibly at $1:0:0:0$ and at the unique singular point $0:1:0:0$ of $\mathbb{P}(1,n,1,1)$. We can prevent $0:1:0:0$ from being in $X_{0,P}$ by choosing a generic $P$ with $P(0,1,0,0)\neq 0$. Thus, we have that $X_{t=0 ,P}$ is non-singular except possibly at $1:0:0:0$.


With $P$ thus fixed, in the affine piece $\{x_0 \neq 0\} \cong \mathbb{C}^3$ we have that $X_{t,P}\cap \{ x_0 \neq 0\} \subset \mathbb{C}^3$ is cut out by the equation 
\begin{align}
P(x_0 =1,x_1 , x_2 , x_3 ) + J^k (f) = t .\label{affine-eq}
\end{align}
The $k$-jet at $(0,0,0)$ of the polynomial on the left-hand side of (\ref{affine-eq}) agrees with that of $f$, so it defines the same germ of analytic function as $f: (\mathbb{C}^3 , 0 ) \to (\mathbb{C}  , 0)$ after a local analytic change of coordinates near $(0,0,0)$. Choose a sufficiently small ball $B_\varepsilon (\mathbb{C}^3)$ in these new coordinates. Further decrease $\varepsilon>0$ and choose a small $\delta>0$ (depending on $\varepsilon$) so that $M_{\varepsilon ,t} = f^{-1}(t) \cap B_\varepsilon (\mathbb{C}^3)$ is a local Milnor fiber of $f$ for $0 < |t|\leq \delta$ (see \S\ref{subsubsection:milnor}). Fix a $t$ in this range and decrease it further, if needed, so that $X_{t,P}$ is non-singular outside $B_\varepsilon (\mathbb{C}^3)$ (this is possible, since $X_{t=0,P}$ is non-singular away from $1:0:0:0$). All combined, we have that $X:= X_{t, P}$ is a non-singular hypersurface in $\mathbb{P}(1,n,1,1)$ with an embedding of a Milnor fiber $M_{\varepsilon , t}$ of $f$.

It remains to determine when this construction satisfies the requirements from item (2) of Proposition \ref{proposition:embedding}. By a general result (\cite[Theorem 3.2.4]{dolgachev}), we have that $X$ is simply-connected.

From the general formula for $K_X$ given in \cite[Theorem 3.3.4]{dolgachev} one has that $K_X  = (d - n -3) H$, where $H$ denotes the hyperplane class $H = c_1 ( \mathcal{O}_{X}(1))$. From this, we have that $K_X$ is divisible by $32$ if and only if 
\begin{align}
n(m-1) \equiv 3 \,  \mathrm{mod} \, 32. \label{nm}
\end{align}



We now compute $\sigma(X)$. From the weighted Euler short exact sequence for $\mathbb{P}(1,n,1,1)$ and the short exact sequence for the normal bundle of $X$, one computes the total Chern class of $X$:
\[
c(TX)=\frac{(1+H)^3(1+nH)}{1+dH}.
\]
From this, and the fact that $H^2 = d/n =m$ (e.g. \cite[Lemma I.6.5]{fletcher}), we obtain
\[
\sigma(X) = \frac{1}{3}p_1 (TX)  = \frac{1}{3} ( c_1(TX)^2-2c_2(TX)) =\frac{m}{3} \bigl(n^2+3-d^2\bigr).
\]
Given (\ref{nm}), an easy calculation using the formula for $\sigma(X)$ shows that $\sigma(X)$ is divisible by $32$ if and only if 
\begin{align}
n \equiv 5 \, \mathrm{or} \, 7 \, \mathrm{mod} \, 8. \label{n}
\end{align}


Also, since $\mathcal{O}_X (1)$ is an ample line bundle, then $K_X$ is ample as long as $n(m-1) >3$. Then $K_X$ pairs trivially with the fundamental classes of vanishing cycles of $f$, embedded in $X$ through $M_{\varepsilon , t} \subset X$, since $K_X$ has a section vanishing along the curve at infinity $X\cap \{x_0 =1\}$ and that is disjoint from $M_{\varepsilon , t}$.

Thus, we can get infinitely-many $X$ satisfying the requirements of Proposition \ref{proposition:embedding}: by performing the above construction for any pair $(n,m) \in (\mathbb{Z}_{>0})^2$ with (\ref{nm}-\ref{n}) and $m\gg0$.
\end{proof}
\begin{proof}[Proof of Corollary \ref{corollary:embedding1}]
Let $X$ be as in Proposition \ref{proposition:embedding}. Since we are assuming that $Y = \partial M$ has $b_1 (Y) =0$ then automatically the Milnor fiber complement $X \setminus M$ is non-degenerate and by Lemma \ref{lemma:isometry} the spin number of the vanishing spheres $S_1 , \ldots , S_\mu$ in $M$ (iterated $d$ times) coincides with the spin number of the same spheres in $X$. Hence, by Theorem \ref{thm:KLMME} the diffeomorphism $h^d = (T_{S_1} \cdots T_{S_\mu } )^d$ is not smoothly isotopic to the identity map on $X$. By \cite{quinn,perron}, it is topologically isotopic to the identity as $X$ is simply-connected and the diffeomorphism acts trivially on $H^2(X,\mathbb{Z})$. Hence $h^d$ is exotic on $X$. 
\end{proof}

\subsection{Examples with $b_1 (Y) >0$}

In our previous example it was not clear whether the Milnor fiber complement $X \setminus M$ is non-degenerate (Definition \ref{definition:non-degenerate}) when $b_1 (\partial M) >0$. Thus, we cannot apply Proposition \ref{proposition:embedding} and Theorem \ref{thm:KLMME} to give examples of exotic diffeomorphisms of that form when $b_1 (\partial M) >0$. 

We now present a special construction in the case $b_1 (Y) >0$, leading to a proof of Corollary \ref{corollary:embedding2}. For this we consider an isolated hypersurface singularity $f : (\mathbb{C}^3 , 0 ) \to ( \mathbb{C}, 0 )$ which is \textit{homogeneous} (i.e. weighted homogeneous with $w_1 = w_2 =w_3 =1$) of degree $d>0$. Then the link $Y = \partial M$ is the total space of the circle bundle of Euler number $-d$ over the non-singular plane curve $C = \{ f=0\} \subset \mathbb{C}P^2$. Since $C$ has genus $g=(d-1)(d-2)/2$, it follows that $b_1 (Y) = 2g= (d-1)(d-2)$. So $b_1 (Y) >0$ as long as $d \geq 3$.

\begin{proposition}\label{proposition:embedding2}
Let $f : (\mathbb{C}^3 , 0 ) \to ( \mathbb{C}, 0 )$ be a homogeneous singularity (i.e. weighted homogeneous with weights $w_1 =w_2=w_3=1$) and degree $d>0$. Suppose $d \equiv 0$ or $6$ mod $8$. Then there exists infinitely many homeomorphism types of closed symplectic $4$-manifolds $W$ such that:
\begin{enumerate}
\item the local Milnor fiber $M$ of $f$ has a smooth embedding in $W$ with $N:= W \setminus M$ non-degenerate (Definition \ref{definition:non-degenerate}), and 
\item $W$ satisfies the assumptions of Theorem \ref{thm:KLMME} for the canonical spin-c structure on $W$ (characterised by $c_1 (\mathfrak{s}) = -c_1(K_W )$, where $K_W$ is the canonical bundle of $W$) and for the vanishing spheres resulting from the embedding from (1).
\end{enumerate}
\end{proposition}

\begin{proof}
We begin with the standard projective compactification of the Milnor fiber $X=\{f(x_1,x_2,x_3)=x_{0}^d\}\subset\mathbb{C}P^3$ and note that $C=X\cap\{x_0=0\}$ is the curve at infinity. 
As before, $X\setminus C$ is the non-compact Milnor fiber of $f$, hence by Lemma \ref{lemma:local-global fibers} the local Milnor fiber $M$ is smoothly embedded in a compact region of $X \setminus C$. The normal bundle of $C \subset X$ is  $\mathcal{O}_C (1) = \mathcal{O}_X (1)|_{C}$. 

Again, $X$ does not satisfy the divisibility requirements from Theorem \ref{thm:KLMME}. In the spirit of the constructions in \cite[\S 5]{KLMME3}, we attempt to modify $X$. We will construct a smooth $4$-manifold $Z$ with an embedding $C \subset Z$ whose normal bundle is $\mathcal{O}_C (-1)$ (opposite to that of $C \subset X$), which will allow us to take the fiber sum $W = X \#_C Z$. We will then verify the required properties for the new manifold $W$.

For this, we consider first the ruled surface $p:R=\mathbb{P}(\mathcal{O}_C\oplus \mathcal{O}_C(2) )\to C$. The zero section $C_0 = \mathbb{P}(\mathcal{O}_C ) \subset R$ has normal bundle $(p^\ast\mathcal{O}_C(2))|_{C_0}$. The section at infinity $C_\infty = \mathbb{P}(\mathcal{O}_C (2)) \subset R$ has normal bundle $p^\ast (\mathcal{O}_C (-2) )|_{C_\infty}$, and its complement $R \setminus C_\infty$ is identified with the total space of $\mathcal{O}_C (2)$. We have $C_0 \sim C_\infty+2p^\ast (\mathcal{O}_C (1))$, where $\sim$ stands for linear equivalence of divisors in $R$.

We want to take $Z$ to be a double cover of $R$ ramified over $C_\infty$, in order to replace the normal bundle $\mathcal{O}_C (-2)$ by its square root $\mathcal{O}_C (-1)$. However, a second branch component is needed to make the total branch divisor in $R$ even. For this, choose an integer $n>0$ and an $n$-fold multisection $B$ of $p$, meaning a smooth curve $B \subset R$ which meets a generic fiber of $R \to C$ in $n$ points. Concretely, on $R \setminus C_\infty=\operatorname{Tot}(\mathcal{O}_C(2))$, with fiber coordinate denoted $z$, choose a section $s\in H^0(C,\mathcal{O}_C (2n))$ and set $B=\{z^n=s\} \subset R$. Since $\mathcal{O}_C (1)$ is very ample, by Bertini's Theorem a generic $s$ only has transverse zeros, and then $B$ is smooth. Let $\Delta = C_\infty + B \subset R$ be divisor given by the (disjoint) union of $C_\infty$ and $B$. Since $B\sim nC_0$, we have
\[
\Delta \sim (n+1)C_\infty+2n\,p^*(\mathcal{O}_C (1)).
\]

In order for $\Delta$ to be even we assume that $n$ is odd, and write $n = 2q-1$. Then $\Delta \sim2(qC_\infty+n\,p^*(\mathcal{O}_C (1)))$, so there is a non-singular double cover $\pi : Z \to R$ branched over $\Delta \subset R$. Concretely, we can build $Z$ as follows.  Let $L = \mathcal{O}_R ( qC_\infty+n\,p^*(\mathcal{O}_C (1))$ on $R$, which has $L^2 \cong \mathcal{O}_R (\Delta )$, and choose a section $\sigma$ of $L^2$ which vanishes transversely along $\Delta$. Letting $u$ denote the fiber coordinate in $\mathrm{Tot}(L)$, we define $Z$ as the locus in $\mathrm{Tot}(L)$ cut out by $u^2 = \sigma$. The ramification curve in $Z$ over $C_\infty$ is isomorphic to $C$, and its normal bundle in $Z$ is isomorphic to $\mathcal{O}_C (1)$. Hence $C\subset X$ and $C\subset Z$ have inverse normal bundles, so we can form the fiber sum $W=X\#_{C} Z$. Since $Z$ is finite over $R$ and $R$ is projective, then so is $Z$. Taking Kähler forms on $X$ and $Z$ with equal total area on $C$, the Gompf construction \cite{gompf} produces a symplectic form on $W = X\#_C Z$.

Recall that $X \setminus M$ is non-degenerate by Lemma \ref{lemma:non-deg}. The same is true for $N := W \setminus M$. To show this, let $\rho : N \to C$ be map induced by restricting the projection $p \circ \pi : Z \to C$ to $N \subset Z$, and observe that the circle bundle projection $Y \to C$ factors through $N \hookrightarrow N$ along the inclusion $Y = \partial N \hookrightarrow N$. The Gysin sequence for the circle bundle gives an isomorphism $H^1 (C, \mathbb{R} ) \cong H^1 (Y, \mathbb{R})$, and the previous observation then gives the surjectivity of $H^1( N, \mathbb{R}) \to H^1( Y , \mathbb{R} )$.\\

Next, we analyse when the requirements from item (2) in Proposition \ref{proposition:embedding2} hold for $W$.  We first show that $W$ is simply-connected. For this, consider again the map $\rho :  N \to C$. If $a_1,\ldots,a_r$ are the zeros of $s$, choose pairwise disjoint disks $D_i \subset C$ around them, and set $C^\circ=C\setminus\bigcup_i\mathrm{int}(D_i)$ and $N^\circ=\rho^{-1}(D^\circ)$. Then $N^\circ\to D^\circ$ is a fiber bundle whose fiber $F$ is a surface of genus $q-1$ and 1 boundary component, obtained by a double cover of a disk branched at $n=2q-1$ points. In particular, $\pi_1(N^\circ)$ is generated by $\pi_1(F)$ together with lifts of generators of $\pi_1(C^\circ)$.

Near a zero $a_i$ of $s$, choose a coordinate $t$ on $D$ such that $s=t$. Then $\rho^{-1}(D_i)$ is given by $u^2=z^n-t$, which is a the total space of the local Milnor fibration for the plane curve singularity $u^2-z^n$ and is therefore contractible. It follows from van Kampen that, after attaching all the $\rho^{-1}(D_i)$ to $N^\circ$, the subgroup generated by $\pi_1(F)$ in $\pi_1 (N^\circ)$ is killed, as are the lifts of loops $\partial D_i$ coming from the base. It follows that $\pi_1 (N) \cong \pi_1 (C)$.

Now $Y=\partial N$ is the circle bundle of $\mathcal O_C(1)$ over $C$, so the projection induces a surjection $\pi_1(Y)\to\pi_1(C)$. Under $\pi_1(N)\cong\pi_1(C)$, this is the map induced by the inclusion $Y\hookrightarrow N$. Hence $\pi_1(Y)\to\pi_1(N)$ is surjective. Finally, since the Milnor fiber $M$ is simply-connected, applying van Kampen to $W=M\cup_Y N$ gives $\pi_1 (W) =1$, as desired.

We now investigate the divisibility requirements on $K_W$ and $\sigma(W)$. Here, varying the parameter $q$ will be useful. For the degree $d$ surface $X\subset \mathbb{C}P^3$ one has $K_X=(d-4)\mathcal{O}_X (1)$, from which it follows that the canonical class $W$ restricts trivially to $M$; and in particular $K_W$ pairs trivially with the vanishing cycles in $M$. On the other side, using $K_C=(d-3)\mathcal{O}_C (1)$ and the double-cover formula, one sees that $K_W|_N=(d+2q-6)\,\rho^\ast \mathcal{O}_C (1)$, which is divisible by $32$ if and only if
\begin{align}
d+2q-6 \equiv 0 \, \text{mod} \, 32. \label{qd}
\end{align}
Thus, by the non-degeneracy of $N$ and Lemma \ref{lemma:isometry}, we have shown that $K_W$ is divisible by $32$ if and only if (\ref{qd}) holds.

The degree $d$ surface $X \subset \mathbb{C}P^3$ has signature $\sigma(X)=d(4-d^2)/3$. If $E=qD_\infty+n\,p^*L \subset R$ denotes half of the branch divisor $\Delta$, then $E\cdot E=2dq(q-1)$, and $\sigma(R) =0$. The double-cover signature formula then gives $\sigma(Z)=-2 \sigma(R) -2E^2=-4dq(q-1)$. Therefore (using again the non-degeneracy of $N$ and Lemma \ref{lemma:non-deg}) we have $\sigma(W)=d(4-d^2)/3-4dq(q-1)$. Using (\ref{qd}), this and a short calculation shows that $\sigma(W)$ is divisible by $32$ if and only if 
\begin{align}
d\equiv 0 \,  \text{or}\,  6 \,\,  \text{mod} \, 8. \label{d}
\end{align} 

Thus, the construction of $W$ arising from choices of $d$ and $q$ satisfying (\ref{qd}-\ref{d}) gives infinitely-many examples with the desired properties. With this, the proof is complete.
\end{proof}

\begin{lemma}\label{lemma:homo}
Let $f : (\mathbb{C}^3 , 0 ) \to ( \mathbb{C}, 0 )$ be a homogeneous singularity (i.e. weighted homogeneous with weights $w_1 =w_2=w_3=1$) and degree $d>0$. The Milnor fiber $M$ of $f$ has
\[
b^+ (M) = \frac{(d-1)(d-2)(d-3)}{3}.
\] 
The spin number of $f$ is given by
\[
\Delta(f) = -\binom d4 \in  \begin{cases}
0 &  \text{if} \quad d < 4\\
\mathbb{Z} & \text{if} \quad d=4\\
\mathbb{Z}/2 & \text{if} \quad d>4
\end{cases}.
\]
\end{lemma}
\begin{proof}
By the general formula (\ref{b+M}) in Appendix \ref{section:appendix}, for a homogeneous singularity $f$ of degree $d$ we have
\[
b^+ (M) =2 \# \{ k \in \mathbb{Z}_{>0}^3 \, | \, k_1 + k_2 + k_3 \leq d -1\} = 2 \binom{d-1}{3} = \frac{(d-1)(d-2)(d-3)}{3}.
\]
For the spin number, Theorem \ref{theorem:spin_weights} gives
\[
\Delta(f)=-\sum_{\substack{k_1,k_2,k_3>0\\ k_1+k_2+k_3<d}}
(d-k_1-k_2-k_3).
\]
The sum counts positive quadruples $(k_1,k_2,k_3,k_4)$ with $k_1+k_2+k_3+k_4\leq d$,
of which there are $\binom d4$. Hence $\Delta(f)=-\binom d4$. 
\end{proof}

We expect that the argument from the proof of Proposition \ref{proposition:embedding2} can be substantially generalised to other weighted homogeneous singularities. The class of homogeneous singularities considered there simply lead to a particularly transparent construction.

\begin{proof}[Proof of Corollary \ref{corollary:embedding2}]
The Seifert-fibered Dehn twist on $Y = \partial M \subset M$ is smoothly isotopic to the diffeomorphism of $M$ given by $h^d$ (fixing a neighborhood of the boundary) where $h$ is the total monodromy of the Milnor fibration, by \cite[Proposition 2.14]{KLMME1}. The proof is now completed from Theorem \ref{thm:KLMME}, Theorem \ref{theorem:spin_weights}, Proposition \ref{proposition:embedding2} and Lemma \ref{lemma:homo}, noting that by Lucas' theorem $\binom d4$ is odd exactly when $d\equiv4,5,6,7\pmod8$, which by Proposition \ref{proposition:embedding2} only leaves the case we consider: $d \equiv 6$ mod $8$.
\end{proof}

\appendix

\section{Tables}\label{section:appendix}

Table \ref{table:spin_numbers} below records the spin numbers of various weighted-homogeneous isolated hypersurface singularities $f$, obtained from Theorem \ref{theorem:spin_weights}. For convenience, we also record the weights and degree $(w_1 , w_2 , w_3 , d)$ (normalised so that $\gcd (w_1 , w_2 , w_3 ) =1$), the $b_1 (Y)$ of the link $Y = \partial M$ of the singularity, and the $b^+ (M)$ of the Milnor fiber $M$. 

The formulae for $b_1 (Y)$ and $b^+ (M)$ in Table \ref{table:spin_numbers} are given from (\ref{b1Y}-\ref{b+M}) below. We briefly explain where these come from. 

Let $m_\alpha$ denote the multiplicity of the spectral number $\alpha$ in the Steenbrink spectrum of an isolated hypersurface singularity $f$, normalized to lie in $(-1,2]$. We have the formula $p_g(f)=\sum_{\alpha\leq 0}m_\alpha$ from \cite[p. 167]{steenbrink-spectrum}. We also have $b_1 (Y) = \mathrm{ker}(h^\ast -1)$ \cite[\S 8]{Milnor} and hence $b_1(Y)=m_0+m_1=2m_0$ (using the spectral symmetry $m_\alpha = m_{1-\alpha}$). Finally, there is Durfee's identity $2p_g (f) = b^+ (M) + b_0 (M)$ \cite[Proposition 3.1]{Durfee1978} and $b_1 (Y) =b_0 (M)$ (since $b_1 (M)=0$ \cite{milnor}). Putting all together, we obtain the formula for $b^+ (M)$ of an isolated hypersurface singularity in terms of the spectrum:
\begin{align}
b^+ (M) = 2\sum_{\alpha <0} m_\alpha = 2 \# \mathrm{Sp}^{-}(f). \label{b+Mgeneral}
\end{align}

When $f$ is weighted-homogeneous, Steenbrink's computation \cite[p. 165]{steenbrink-spectrum} shows that the non-positive part consists of the spectral numbers $-a(k)/d$, indexed by $k\in\mathbb{Z}_{>0}^3$ with $a(k):= d - \sum_{i=1}^3 w_i k_i \geq 0$. Consequently, we obtain the desired formulae for $b_1 (Y)$ and $b^+ (M)$:
\begin{align}
 b_1(Y)& =2\#\{k\in\mathbb{Z}_{>0}^3 \, | \, a(k)=0\} \label{b1Y}\\
b^+(M) & = 2\#\{k\in\mathbb{Z}_{>0}^3 \, | \,a(k)>0\}. \label{b+M}
\end{align}

\begin{longtable}{@{}lcccc@{}}
\caption{Spin numbers $\Delta(f)$ of weighted-homogeneous isolated
hypersurface singularities $f$ in three variables $x,y,z$, with link $Y^3 = \partial M$ and Milnor fiber $M^4$. The entries in the
last column are understood as integers when $b^+(M)=2$
and modulo $2$ when $b^+(M)>2$.}
\label{table:spin_numbers}\\

\toprule
$f(x,y,z)$ & $(w_1,w_2,w_3;d)$
    & $b_1(Y)$ & $b^+(M)$ & $\Delta(f)$ \\
\midrule
\endfirsthead

\toprule
$f(x,y,z)$ & $(w_1,w_2,w_3;d)$
    & $b_1(Y)$ & $b^+(M)$ & $\Delta(f)$ \\
\midrule
\endhead

\bottomrule
\endfoot


$x^2+y^3+z^7$       & $(21,14,6;42)$ & 0 & 2 & $-1$ \\
$x^2+y^3+z^8$       & $(12,8,3;24)$  & 0 & 2 & $-1$ \\
$x^2+y^3+z^9$       & $(9,6,2;18)$   & 0 & 2 & $-1$ \\
$x^2+y^3+z^{10}$    & $(15,10,3;30)$ & 0 & 2 & $-2$ \\
$x^2+y^3+z^{11}$    & $(33,22,6;66)$ & 0 & 2 & $-5$ \\
$x^2+y^4+z^5$       & $(10,5,4;20)$  & 0 & 2 & $-1$ \\
$x^2+y^4+z^7$       & $(14,7,4;28)$  & 0 & 2 & $-3$ \\
$x^2+y^5+z^6$       & $(15,6,5;30)$  & 0 & 2 & $-4$ \\
$x^3+y^3+z^5$       & $(5,5,3;15)$   & 0 & 2 & $-2$ \\

\addlinespace

$x^2+y^3+yz^5$      & $(15,10,4;30)$ & 0 & 2 & $-1$ \\
$x^2+y^3+yz^7$      & $(21,14,4;42)$ & 0 & 2 & $-3$ \\
$x^2+y^4+yz^5$      & $(10,5,3;20)$  & 0 & 2 & $-2$ \\
$x^2+y^5+yz^5$      & $(25,10,8;50)$ & 0 & 2 & $-7$ \\
$x^2y+y^3z+z^5$     & $(11,8,6;30)$  & 0 & 2 & $-5$ \\
$x^3y+y^3z+z^3$     & $(7,6,9;27)$   & 0 & 2 & $-5$ \\
$x^2y+y^2z+z^4x$    & $(5,7,3;17)$   & 0 & 2 & $-2$ \\
$x^2y+y^3z+z^3x$    & $(7,5,4;19)$   & 0 & 2 & $-3$ \\

\addlinespace

$x^2+y^3+z^{12}$    & $(6,4,1;12)$   & 2 & 2 & $-1$ \\
$x^2+y^4+z^8$       & $(4,2,1;8)$    & 2 & 2 & $-1$ \\
$x^3+y^3+z^6$       & $(2,2,1;6)$    & 2 & 2 & $-1$ \\
$x^2+y^6+yz^5$      & $(3,1,1;6)$    & 4 & 2 & $-1$ \\
$x^4+y^4+z^4$       & $(1,1,1;4)$    & 6 & 2 & $-1$ \\

\midrule


$x^2+y^3+z^{13}$    & $(39,26,6;78)$ & 0 & 4 & 0 \\
$x^2+y^3+z^{14}$    & $(21,14,3;42)$ & 0 & 4 & 1 \\
$x^2+y^3+z^{16}$    & $(24,16,3;48)$ & 0 & 4 & 1 \\
$x^2+y^5+z^7$       & $(35,14,10;70)$& 0 & 4 & 0 \\
$x^2+y^5+z^8$       & $(20,8,5;40)$  & 0 & 4 & 1 \\
$x^3+y^3+z^7$       & $(7,7,3;21)$   & 0 & 4 & 1 \\
$x^3+y^4+z^5$       & $(20,15,12;60)$& 0 & 4 & 0 \\

\addlinespace

$x^3+y^4+yz^4$      & $(16,12,9;48)$ & 0 & 4 & 1 \\
$x^2y+y^3z+z^6$     & $(13,10,6;36)$ & 0 & 4 & 0 \\
$x^2y+y^3z+z^4x$    & $(9,7,4;25)$   & 0 & 4 & 0 \\

\addlinespace

$x^2+y^3+z^{18}$    & $(9,6,1;18)$   & 2 & 4 & 1 \\
$x^2+y^3+yz^{12}$   & $(9,6,1;18)$   & 2 & 4 & 1 \\

\midrule


$x^2+y^3+yz^{13}$   & $(39,26,4;78)$ & 0 & 6 & 1 \\
$x^2+y^7+yz^5$      & $(35,10,12;70)$& 0 & 6 & 1 \\
$x^3+y^4+z^7$       & $(28,21,12;84)$& 0 & 6 & 0 \\
$x^2y+y^4z+z^6$     & $(19,10,8;48)$ & 0 & 6 & 1 \\
$x^2y+y^3z+z^6x$    & $(13,11,4;37)$ & 0 & 6 & 1 \\

\midrule


$x^3+y^5+z^7$       & $(35,21,15;105)$& 0 & 8 & 0 \\
$x^4y+y^4z+z^4$     & $(13,12,16;64)$ & 0 & 8 & 1 \\
$x^3y+y^3z+z^5$     & $(11,12,9;45)$  & 0 & 8 & 0 \\
$x^2y+y^5z+z^5x$    & $(7,3,2;17)$    & 2 & 8 & 1 \\
$x^5+y^5+z^5$       & $(1,1,1;5)$     & 12 & 8 & 1 \\

\midrule


$x^3+y^4+yz^8$      & $(32,24,9;96)$  & 0 & 10 & 1 \\
$x^3y+y^3z+z^7$     & $(5,6,3;21)$    & 0 & 10 & 1 \\
$x^3y+y^3z+z^6x$    & $(13,16,7;55)$  & 0 & 10 & 1 \\
$x^3y+y^5z+z^5$     & $(7,4,5;25)$    & 2 & 10 & 1 \\

\addlinespace

$x^4+y^5+z^6$       & $(15,12,10;60)$ & 0 & 12 & 1 \\
$x^4+y^5+yz^5$      & $(25,20,16;100)$& 0 & 12 & 1 \\
$x^3y+y^4z+z^5x$    & $(16,13,9;61)$  & 0 & 12 & 0 \\

\addlinespace

$x^3+y^6+z^7$       & $(14,7,6;42)$   & 0 & 14 & 1 \\
$x^3y+y^3z+z^7x$    & $(15,19,7;64)$  & 0 & 14 & 1 \\
$x^4+y^5+z^8$       & $(10,8,5;40)$   & 0 & 18 & 1 \\
$x^5+y^5+z^6$       & $(6,6,5;30)$    & 0 & 20 & 1 \\
$x^4y+y^4z+z^5x$    & $(16,17,13;81)$ & 0 & 20 & 0 \\

\midrule


\multicolumn{5}{@{}l}{\textit{Some infinite families:}}\\
\addlinespace

$x^2+y^3+z^r$
 & $(3r,2r,6;6r)$
 & 0 & $2n$
 & $\begin{cases}
       0 & n\text{ even}\\
       1 & n\text{ odd}
     \end{cases}$ \\
\quad $r=6n+1,\,6n+5,\ n\geq 2$
 & & & & \\

\addlinespace

$x^2+y^3+yz^r$
 & $(3r,2r,4;6r)$
 & 0 & $2n$
 & $\begin{cases}
       0 & n\text{ even}\\
       1 & n\text{ odd}
     \end{cases}$ \\
\quad $r=4n+1,\,4n+3,\ n\geq 2$
 & & & & \\

\addlinespace

$x^2+y^3+z^{6n}$
 & $(3n,2n,1;6n)$
 & 2 & $2n-2$
 & $\begin{cases}
       0 & n\equiv 0,1\pmod{4}\\
       1 & n\equiv 2,3\pmod{4}
     \end{cases}$ \\
\quad $n\geq 3$
 & & & & \\

\addlinespace

$x^m+y^m+z^m$
 & $(1,1,1;m)$
 & $(m-1)(m-2)$
 & $2\binom{m-1}{3}$
 & $\begin{cases}
       0 & m\bmod 8<4\\
       1 & m\bmod 8\geq 4
     \end{cases}$ \\
\quad $m\geq 5$
 & & & & \\

\end{longtable}

\printbibliography

\end{document}